\documentclass[11pt,letterpaper]{article}
\usepackage[margin=1in]{geometry}
\usepackage{amsmath,amssymb,amsthm,mathtools,booktabs,array,enumitem}
\usepackage{graphicx}
\usepackage[hidelinks,bookmarksnumbered]{hyperref}
\makeatletter
\newenvironment{manuscriptfigure}
    {\begin{figure}[!htb]\centering}
  {\end{figure}}
\makeatother
\newtheorem{theorem}{Theorem}[section]
\newtheorem{lemma}[theorem]{Lemma}
\newtheorem{proposition}[theorem]{Proposition}
\newtheorem{corollary}[theorem]{Corollary}

\theoremstyle{definition}
\newtheorem{definition}[theorem]{Definition}

\theoremstyle{remark}
\newtheorem{remark}[theorem]{Remark}
\newtheorem{gapx}[theorem]{Open questions}

\numberwithin{equation}{section}
\hypersetup{bookmarksdepth=2}
\newcommand{\UAeps}{\varepsilon}
\newcommand{\UALt}{\widetilde{L}}
\newcommand{\UARt}{\widetilde{R}}

\newcommand{\UAR}{\mathbb{R}}
\newcommand{\UAF}{\mathcal{F}}
\newcommand{\UAHS}{\mathrm{HS}}
\newcommand{\UAnorm}[1]{\left\lVert #1 \right\rVert}
\newcommand{\UAabs}[1]{\lvert #1 \rvert}
\newcommand{\UAgm}{\mathfrak m}

\newcommand{\UAind}{\mathbf{1}}
\newcommand{\UAlogp}{\log_{2,+}}

\newcommand{\UALam}{\Lambda_\UAeps}
\newcommand{\UACell}{\mathcal C}
\newcommand{\UAball}{\mathbb B}
\newcommand{\UAie}{i.e.\ }

\DeclareMathOperator{\UAdist}{dist}
\DeclareMathOperator{\UAdiam}{diam}

\DeclareMathOperator{\UArank}{rank}
\DeclareMathOperator{\UATr}{Tr}
\DeclareMathOperator{\UALip}{Lip}
\DeclareMathOperator{\UAMink}{\mathcal{M}}

\newcommand{\UCF}{\mathcal F}
\newcommand{\UCeps}{\varepsilon}
\newcommand{\UCLt}{\widetilde L}

\newcommand{\UCrank}{\operatorname{rank}}

\title{Sharp coordinate decompositions and explicit Fourier concentration bounds}
\author{Ahmadreza Azimifard}
\date{December 30, 2026}
\hypersetup{pdftitle={Sharp coordinate decompositions and explicit Fourier concentration bounds},pdfauthor={Ahmadreza Azimifard}}
\begin{document}
\maketitle
\begin{abstract}
We bound the number $\Lambda_\varepsilon(cA,B)$ of eigenvalues in the
plunge region, the range between $\varepsilon$ and $1-\varepsilon$, of
the Fourier concentration operator
$P_{cA}\mathcal F^{-1}P_B\mathcal FP_{cA}$ when $B$ is a finite disjoint
union of axis-parallel boxes. For admissible spatial sets, upper bounds
of order $c^{d-1}$, times a spectral logarithm and a single second
logarithm, are already known in the leading range. We ask how explicitly
the constant can be computed from the geometry of the spatial set. When
$A$ has a finite decomposition into recursive coordinate cells, which lie
between the graphs of two functions that are Lipschitz in the maximum
norm, we measure it by its slope $\Lambda$ and its number of cells $N$. For the standard simplex and the Euclidean ball the optimal slope is
$d-1$: the simplex is a single cell, and a recursion on the dominant
coordinate decomposes the ball, up to a null set, into at most $2^{d-1}d!$ cells, a number
we do not claim to be minimal. Every bounded full-dimensional $C^1$
convex body in $\mathbb R^3$ has finite decompositions of every slope
greater than $2$, and $2$ is the infimum; whether it is attained for
every such body remains open. An estimate for a single graph face, with absolute base constant
$200$, turns a decomposition into the bound
$\Lambda_\varepsilon(cA,B)\le KDR_A(cd_A+D)^{d-1}$ for all $c>0$ and
$0<\varepsilon<1/2$, where $D=\ln(1/[\varepsilon(1-\varepsilon)])$,
$d_A=\operatorname{diam}A$, $R_A=1+\log_{2,+}(cd_A/D)$, and $K$ depends
only on $d$, $\Lambda$, $N$ and the side lengths of the boxes. We also
prove a stability estimate, with a shifted spectral threshold, for
changes of the spatial set at a fixed frequency set. For spatial sets
with finite boundary content we recover the known rate in the leading
range by a Whitney argument whose constant is explicit up to a tube
constant at finite scales.

\end{abstract}
\section{Introduction}\label{sec:intro}
Let $A,B\subset\mathbb R^d$ be bounded measurable sets. The Fourier
concentration operator
\[
 S_{A,B}=P_A\mathcal F^{-1}P_B\mathcal FP_A
\]
measures how much of the energy of a function supported in $A$ lies at
frequencies in $B$. For sets of positive measure, the eigenvalues
cluster near $0$ and near $1$ as the spatial set is dilated. Those in
between, say in $(\varepsilon,1-\varepsilon)$, form the \emph{plunge
region}, and this paper bounds their number when the frequency set is
made of boxes.

General upper bounds are already known. For fixed sets of positive
measure whose boundaries have finite upper Minkowski content, Kulikov
and Dam Larsen \cite{KDL}, cited below as KDL, and Azimifard, Hughes,
Israel and Mayeli \cite{AHIM} obtain bounds of order $c^{d-1}$, where $c$ is the dilation,
times factors logarithmic in $c$ and $1/\varepsilon$, over specified
ranges of $\varepsilon$. For box frequency sets the rate in our bounds is
known in that class. We return to these results at the end of this
section.

Our aim is explicit geometric information. The constants in our bound
are computed from a decomposition of the spatial set into recursive
coordinate cells, each lying between the graphs of two functions that
are Lipschitz in the maximum norm. A decomposition is measured by its
slope $\Lambda$ and its number of cells $N$. We find decompositions of
optimal slope for balls and standard simplices, and of slope arbitrarily
close to optimal for $C^1$ convex bodies in three dimensions.

Our Fourier transform is
\[
 \mathcal Ff(\xi)=\int_{\mathbb R^d}e^{-2\pi ix\cdot\xi}f(x)\,dx,
 \qquad P_Ef=\mathbf1_Ef,\qquad Q_B=\mathcal F^{-1}P_B\mathcal F.
\]
Only the spatial set is dilated. Write
\begin{equation}\label{eq:setting}
 S_c=P_{cA}Q_BP_{cA},\qquad
 X_c=P_{(cA)^c}Q_BP_{cA},\qquad
 \Lambda_\varepsilon(cA,B)
 =\#\{n:\varepsilon<\lambda_n(S_c)<1-\varepsilon\}.
\end{equation}
We call $X_c$ the leakage operator and $\Lambda_\varepsilon(cA,B)$ the
plunge count.
The operators $S_c$ are positive trace-class contractions, with
$\operatorname{Tr}S_c=c^d|A||B|$. Eigenvalues and singular values
are counted with multiplicity. For $0<\varepsilon<1/2$, put
\begin{equation}\label{u3:eq:parameters}
 L=\ln(1/\varepsilon),\qquad
 D=\widetilde L=\ln\frac1{\varepsilon(1-\varepsilon)}.
\end{equation}
Thus $L\le D\le2L$ and $D>\ln4$.
Unmarked logarithms are natural; $\log_{2,+}t=\max(0,\log_2t)$
and $\ln_+t=\max(0,\ln t)$, with their positive-part values at zero
taken to be zero when used in a limiting formula.
For a positive compact contraction $S$, write
$\Lambda_\varepsilon(S)=\#\{n:\varepsilon<\lambda_n(S)<1-\varepsilon\}$.
For a compact operator $Y$, write
$\mathcal M_p(Y)=\|Y\|_p^p=\sum_ns_n(Y)^p$ and
$n(t;Y)=\#\{n:s_n(Y)>t\}$ for $t>0$.
The Schatten exponent $p$ is independent of $D$ until we count
eigenvalues; at that step we choose $p=1/D$.

A box is a Cartesian product of bounded intervals, so its sides are
parallel to the coordinate axes.
Euclidean norms and distances are used unless another norm is specified.
For a graph over a coordinate base, the Lipschitz constant always uses
the maximum norm on that base. For a bounded set $\Gamma$, define
\[
 \mathcal M^*(\Gamma)=\limsup_{t\downarrow0}
 \frac{|\{x:\operatorname{dist}_2(x,\Gamma)<t\}|}{2t}.
\]
We call a bounded measurable set $E$ admissible when
$\mathcal M^*(\partial E)<\infty$.
This condition implies $|\partial E|=0$ and
$E=\operatorname{int}E$ up to a null set. Estimates at a definite scale
need tube bounds at that scale, which we state where they are used.

Some letters are used in more than one sense. The slope $\Lambda$ of a
skeleton is geometric, whereas $\Lambda_\varepsilon$ is always a plunge
count; for a set $E$, $\Lambda(E)$ is the infimum of the slopes of its
recursive skeletons, so a particular construction only bounds it from
above. The spectral parameter $D=\widetilde L$ of
\eqref{u3:eq:parameters} is distinct from local uses of the letter $D$:
a diameter in Section~\ref{u1:sec:rskel}, a $(d-1)$-dimensional base domain in
Theorem~\ref{u1:thm:ball}, and $1/p$ for a general Schatten exponent in
Section~\ref{u1:sec:prelim} and Appendix~\ref{u1:sec:t2}, which becomes
$\widetilde L$ only after the spectral choice $p=1/\widetilde L$; and,
in the proof of Theorem~\ref{u1:t1:thm:pert}, $D_\pm$ denote the sets
$E\setminus E'$ and $E'\setminus E$.
From Section~\ref{u1:sec:rskel} on, the undilated set, which is the set
$A$ of Theorem~\ref{thm:intro-coordinate}, is written $A_0$, and from
Section~\ref{u1:sec:prelim} on, $A$ denotes the dilated set $cA_0$, except in
the caption of Figure~\ref{fig:box-spectral-scaling}, which keeps the
notation of \eqref{eq:setting}. Thus
$d_0=\operatorname{diam}A_0$ is the $d_A$ of that theorem,
$\widetilde L=D$ and $\widetilde R=R_A$. The
concentration operator depends only on the almost-everywhere class of the
spatial set (Lemma~\ref{u1:lem:skeleton-representative}), so open and
closed convex bodies are interchangeable.

A recursive coordinate cell is a bounded open interval in dimension one.
In higher dimensions it lies between the graphs of two Lipschitz
functions, its walls, over a recursive cell of one lower dimension
(an interval sandwich).
A recursive $\Lambda$-skeleton is a finite disjoint family of such
cells, with walls of Lipschitz constant at most $\Lambda$, covering the
set up to a null set (Definition~\ref{u1:def:rskel}).
The graphs are taken over coordinate hyperplanes, with the coordinates
in any order; rotated charts are not allowed.

\begin{theorem}[Constructive geometry and box-frequency concentration]
\label{thm:intro-coordinate}
Let $d\ge2$.
\begin{enumerate}[label=\textup{(\roman*)},leftmargin=*]
\item The standard simplex $\Delta^d=\{x_i>0,\ \sum_i x_i<1\}$ and
the Euclidean unit ball $\mathbb B^d$ have optimal recursive
coordinate slope $d-1$. The simplex is one cell; the ball has a
construction with at most $2^{d-1}d!$ cells.
\item Every bounded full-dimensional $C^1$ convex body in $\mathbb R^3$
has a finite recursive $\Lambda$-skeleton for each $\Lambda>2$.
The infimum of its admissible slopes is $2$.
\item Suppose $A$ has a chosen recursive $\Lambda$-skeleton with
$N$ cells and diameter $d_A>0$, and
$B=\bigsqcup_{j=1}^M B_j$ is a finite disjoint union of axis-parallel
boxes with positive sides $b_i^{(j)}$. For every $c>0$ and
$0<\varepsilon<1/2$,
\begin{equation}\label{eq:intro-coordinate}
 \Lambda_\varepsilon(cA,B)
 \le K D R_A(cd_A+D)^{d-1},
 \qquad R_A=1+\log_{2,+}(cd_A/D),
\end{equation}
where
\[
 K=e^{1/2}200^d(1+\Lambda)^{d-1}2dN
             \sum_{j=1}^M\prod_{i=1}^d(1+b_i^{(j)}).
\]
\end{enumerate}
\end{theorem}
Parts (i) and (ii) are proved in Section~\ref{sec:geometry}; part (ii)
is Theorem~\ref{u1:thm:c1-convex-three}. Part (iii) is
\eqref{u1:eq:tower-strong-unexpanded}, obtained in
Section~\ref{sec:boxes} by applying the face theorem of
Section~\ref{u1:sec:prelim} to each face of the skeleton and summing.

The constant $K$ is computed from the chosen skeleton and the sides of
the boxes; no unspecified regularity constant enters. For the simplex
and the ball one may take $\Lambda=d-1$ and the cell counts of part~(i).
If $D\le cd_A$, the bound \eqref{eq:intro-coordinate} gives
$C c^{d-1}D(1+\ln_+(cd_A/D))$, with $C$ explicit in $d$, $d_A$ and $K$
(see Corollary~\ref{u1:cor:kdl}).

The lower bounds for the slope come from boundary normals. A flat facet
of the essential boundary with unit normal $n$ forces
$\Lambda\ge\|n\|_1/\|n\|_\infty-1$ (Theorem~\ref{u1:thm:lower}).
A separate density argument gives $\Lambda\ge d-1$ for convex bodies
with a differentiable boundary point of diagonal normal, including the
ball (Corollary~\ref{u1:cor:ball-lower}).

For the simplex and the ball these bounds are attained. The simplex is
one cell of slope $d-1$ (Theorem~\ref{u1:thm:simplex}), and a recursion
on the dominant coordinate gives the ball a skeleton of slope $d-1$ with
at most $2^{d-1}d!$ cells (Theorem~\ref{u1:thm:iterated-k}). We do not
claim that this number is minimal. Axis-aligned ellipsoids, convex
polytopes and, by Paw\l ucki's theorem, bounded open definable sets also
have finite skeletons, but we do not claim that their slopes are optimal.
Here and below, definable means definable in a fixed o-minimal expansion
of the real field.

In three dimensions, a bounded full-dimensional $C^1$ convex body
$K\subset\mathbb R^3$ has a recursive $\Lambda$-skeleton for each
$\Lambda>2$, with at most
$7(\lceil\operatorname{diam}K/h\rceil+1)^3$ cells at a protected chart
scale $h$ (Theorem~\ref{u1:thm:c1-convex-three}). The infimum of the
slopes is $2$. The ball attains it (Theorem~\ref{u1:thm:ball}), and it
remains open whether every such body does.

The analytic input is an estimate for a single graph face. Let $0<p\le1$
and $D=1/p$. For one centered axis-parallel frequency box with sides
$b_i$, take an input set in the prism of depth $\delta$ below a
$\Lambda$-Lipschitz graph over a tangential box with sides $L_i$, and a
measurable output set above that graph. The Schatten $p$-mass of the
resulting interaction is at most
\[
200^d(1+\Lambda)^{d-1}\prod_{i=1}^d(1+b_i)\,DR_\delta
\prod_{i=2}^d(\max(L_i,\delta)+D),
\qquad R_\delta=1+\log_{2,+}(\delta/D)
\]
(Theorem~\ref{u1:thm:face}). To prove this, on each dyadic shell, at
normal depth $h$, we cut the tangential variables into windows of side at
most $h/(12\Lambda)$, so small that the graph cannot close the normal gap
between an input window and the outputs near it; a constant graph needs
only one window. Outputs farther away are sorted by the first tangential
coordinate in which they are separated from the window. The resulting
bound covers all tangential variables, and this is why the slope and the
number of cells pass explicitly into the final estimate. Summing over
the faces of a skeleton gives Theorem~\ref{u1:thm:main}.

We also compare the counts of two spatial sets. For measurable sets
$E,E'$ of finite measure and a fixed frequency set $B$ of finite measure,
\[
\Lambda_\varepsilon(E,B)\le\Lambda_{\varepsilon-\eta}(E',B)
+|E\triangle E'|\,|B|/\eta,
\qquad 0<\eta<\varepsilon,
\]
and there is a corresponding lower bound with threshold $\varepsilon+\eta$
for $0<\eta<1/2-\varepsilon$ (Theorem~\ref{u1:t1:thm:pert}).

The concentration problem originates in the work of Slepian,
Landau and Pollak; the rotational formulation in higher dimensions
is classical \cite{Slepian64}. Quantitative eigenvalue estimates include
\cite{HIM2,Israel15,IM24,Kulikov26,MRS}.
Kulikov and Dam Larsen \cite[Theorems 1.3 and 1.6]{KDL} prove the
single-logarithm rate when one set is a finite union of parallelepipeds with disjoint interiors
and the other is a general admissible set, and a squared-logarithm bound
for general admissible pairs, together with stronger deep-regime
information. For box frequency sets we add an explicit estimate for each
face, with constants computed from a decomposition of $A$ and the sides
of the boxes. Appendix~\ref{u1:sec:t2} recovers their upper rate for
axis-parallel boxes, in the range of Theorem~\ref{u1:t2:thm:main}, with
the one-dimensional estimates used here.

Azimifard, Hughes, Israel and Mayeli \cite[Theorem 1.1]{AHIM} prove
the general single-logarithm estimate for Minkowski-regular domains,
including fractional and unequal boundary codimensions.
For fixed admissible positive-measure pairs in $d\ge2$, their result
gives, in the present notation,
\begin{equation}\label{eq:general-literature-bound}
 \Lambda_\varepsilon(cA,B)\le
 C_{d,A,B,\gamma}c^{d-1}D(1+\ln_+(c/D)),
 \qquad c\ge2,\quad D\le\gamma c,
\end{equation}
for each fixed $\gamma>0$.
Their proof uses positive band-limited smoothing.

For an exact comparison, their unitary transform is
$\mathcal U=V\mathcal F$, where
$Vg(\eta)=(2\pi)^{-d/2}g(\eta/(2\pi))$.
Hence
\begin{equation}\label{eq:fourier-comparison}
 \mathcal U^{-1}P_{2\pi B}\mathcal U=Q_B.
\end{equation}
Their frequency set is therefore $2\pi B$ for the same spatial set.
Their spectral logarithm is $\tau=\log_2(1/\varepsilon)=L/\ln2$,
so $D/(2\ln2)\le\tau\le D/\ln2$.
Their tubes are taken in the maximum norm and ours in the Euclidean norm.
For a bounded set $H$ let $H_t^q$ be the set of points at $\ell^q$
distance less than $t$ from $H$; then
$H_t^2\subset H_t^\infty\subset H_{\sqrt d\,t}^2$.
At codimension one, scaling $B$ to $2\pi B$ scales an enclosing cube
side by $2\pi$ and its tube constant by $(2\pi)^{d-1}$.
These changes give \eqref{eq:general-literature-bound} with constants
that depend on the sets; we do not extract numerical values for them.

Coordinate Lipschitz cells and decompositions into definable cells are
classical \cite{Kurdyka92,KurdykaParusinski06,Parusinski94,Pawlucki2008}.
We also use McShane's extension theorem \cite{McShane},
Fourier--Motzkin elimination \cite{Ziegler}, standard facts about pairs
of projections and Schatten classes \cite{Halmos,Rotfeld}, and the
one-dimensional, tensor and centering estimates of
\cite{Afard1d,AfardI}, which are proved again here.
Our geometric results concern sharp coordinate slopes and explicit
constructions in the classes stated above.

No figure is used in a proof. Figures~\ref{fig:interval-spectrum},
\ref{fig:box-spectral-scaling} and~\ref{fig:spatial-stability-mechanism}
include floating-point computations for interval and square pairs, for
which we give no rigorous error bounds.
Figures~\ref{fig:coordinate-geometry} and~\ref{fig:graph-face-mechanism}
are schematics of exact configurations, and
Figure~\ref{fig:boundary-tubes} plots exact elementary areas.

\section{Spectral preliminaries}\label{sec:framework}
Put $X=P_{A^c}Q_BP_A$. The identity $X^*X=S_{A,B}-S_{A,B}^2$, which is standard for a pair of
projections \cite{Halmos}, turns a Schatten bound for this leakage operator into a bound for the plunge
count. This section states the standard facts about approximation numbers
and Schatten classes \cite{Rotfeld} in the form we use.

\begin{lemma}[Projection and approximation calculus]\label{u3:lem:projection}\label{u1:d2:lem:svcalc}\label{u1:d2:lem:plunge}
For $P=P_{cA}$, $Q=Q_B$ and $X=P^\perp QP$, one has
$X^*X=PQP-(PQP)^2$ and, for every $p>0$ for which the right side is
finite,
\begin{equation}\label{u3:eq:plunge}
 \Lambda_\UCeps(cA,B)\le[\UCeps(1-\UCeps)]^{-p/2}\|X\|_p^p.
\end{equation}
At $p=1/\UCLt$ the prefactor is $e^{1/2}$.
If $F$ has rank at most $N$, then
$s_{N+1}(Y)\le\|Y-F\|$. Also $s_{j+k+1}(Y+Z)\le s_{j+1}(Y)+s_{k+1}(Z)$: sum
rank-$j$ and rank-$k$ approximants and use the norm triangle inequality.
Bounded factors satisfy
$s_n(UYV)\le\|U\|\|V\|s_n(Y)$.
\end{lemma}
\begin{proof}
The projection identity follows by multiplication. The Fourier restriction
map $P_B\UCF P_{cA}$ is Hilbert--Schmidt with squared norm $|cA||B|$,
so $PQP$ is a positive trace-class contraction and $X$ is compact.
The squared singular values of $X$ are the eigenvalues
$\lambda_n(1-\lambda_n)$. These exceed $\UCeps(1-\UCeps)$ exactly in the
plunge interval; counting them proves \eqref{u3:eq:plunge}.
The rank and ideal inequalities follow from the minimum-error
characterization of singular values, obtained by truncating their
singular-vector expansion and testing on the first $N+1$ right vectors.
\end{proof}

Figure~\ref{fig:interval-spectrum} illustrates the open threshold window
and the identity $X^*X=S-S^2$ on an interval.
\begin{manuscriptfigure}
\includegraphics[width=\textwidth]{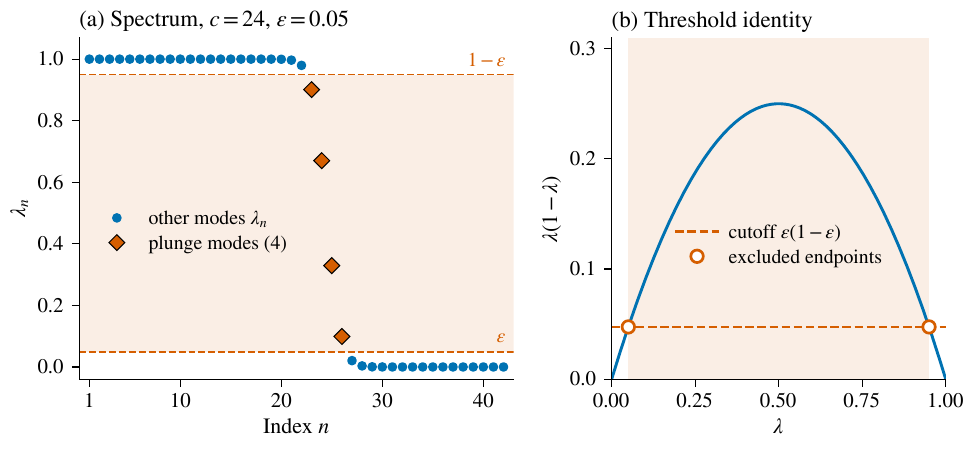}
\caption{An interval spectrum and the identity \(X^*X=S-S^2\) of
Lemma~\ref{u3:lem:projection}. For \(A=B=(-1/2,1/2)\), \(c=24\) and
\(\varepsilon=0.05\), panel (a) shows a 384-point Gauss--Legendre
Nystr\"om approximation to the kernel
\(\sin(\pi(x-y))/(\pi(x-y))\) on \((-12,12)\).
The computed count in \((0.05,0.95)\) is four at all three checked
orders, 128, 256 and 384.
Panel (b) shows the exact equivalence
\(\varepsilon<\lambda<1-\varepsilon\) if and only if
\(\lambda(1-\lambda)>\varepsilon(1-\varepsilon)\).
Open circles exclude the endpoints.}
\label{fig:interval-spectrum}
\end{manuscriptfigure}

\begin{lemma}[Schatten summation]\label{u3:lem:subadditivity}
For $0<p\le1$ and compact operators on fixed Hilbert spaces,
\[
 \Big\|\sum_jY_j\Big\|_p^p\le\sum_j\|Y_j\|_p^p.
\]
For a countable sum with finite right side, the sum converges in operator
norm and in the Schatten $p$ quasi-norm.
\end{lemma}
\begin{proof}
For trace-class $Y$ and $t>0$ put $\Phi_t(Y)=\sum_n\min(s_n(Y),t)$.
The rank inequality gives the variational formula
\[
 \Phi_t(Y)=\inf_{R\ \mathrm{finite\ rank}}
 \{t\UCrank R+\|Y-R\|_1\}.
\]
Indeed, a rank-$r$ perturbation leaves trace-norm error at least
$\sum_{n>r}s_n(Y)$; truncating just the singular values greater than $t$
attains the infimum. Subadditivity of rank and the trace-norm triangle
inequality imply $\Phi_t(Y+Z)\le\Phi_t(Y)+\Phi_t(Z)$.
For $0<p<1$ use
\[
 s^p=p(1-p)\int_0^\infty\min(s,t)t^{p-2}\,dt
\]
and Tonelli's theorem. Finite $S_p$ mass implies trace class, so this
proves the assertion whenever its right side is finite; otherwise it is
automatic. The case $p=1$ is the trace-norm triangle inequality.
For countable sums, the finite-sum result and
$\|Y\|^p\le\|Y\|_p^p$ give an operator-norm limit. It is compact.
Continuity of singular values and Fatou's lemma prove the bound and,
applied to tails, convergence in $S_p$.
\end{proof}

\begin{lemma}[Fourier rectangles]\label{u3:lem:rectangle}
If $I,J$ are axis-parallel boxes with positive side lengths $r_i,b_i$,
then, for $0<p\le1$,
\begin{equation}\label{u3:eq:rectangle}
 \|P_J\UCF P_I\|_p^p\le\prod_{i=1}^d(\pi e r_i b_i+4/p).
\end{equation}
The same bound holds after restriction to arbitrary measurable subsets
of either box. Every approximation used here has finite rank in all
input coordinates.
\end{lemma}
\begin{proof}
In one dimension, center the intervals by unitary phases. The Fourier
kernel is $e^{-2\pi ix\xi}$ with $2\pi|x\xi|\le\pi rb/2$.
Its Taylor polynomial through degree $N-1$ has rank at most $N$.
The integral remainder on the real axis has modulus at most
$(2\pi|x\xi|)^N/N!$. Thus
\[
 s_{N+1}\le\sqrt{rb}\left(\frac{\pi e rb}{2N}\right)^N
 \le\sqrt{rb}\,2^{-N}\quad(N\ge\pi e rb).
\]
All coefficients are square-integrable on finite intervals.
Set $N_0=\lceil\pi e rb\rceil$. Since the Fourier restriction is a
contraction and $\sqrt u\,2^{-\pi eu}\le1$ for $u>0$,
\[
 \sum_ns_n^p\le N_0+\sum_{m\ge0}2^{-mp}
 \le\pi e rb+1+3/p\le\pi e rb+4/p.
\]
Here $(1-e^{-x})^{-1}\le1+x^{-1}$ and $1+1/\log2<3$.
The box operator is a tensor product. Tensor products of its singular
vectors give all nonzero singular values, and Tonelli's theorem factors their
$p$-sums. Tensor Taylor truncations have rank at most $\prod_iN_i$;
there is no uncompressed tangential variable. Input or output restriction
uses Lemma~\ref{u3:lem:projection}.
\end{proof}

\section{Recursive coordinate cells}
\label{u1:sec:rskel}
When the frequency set is made of boxes, we decompose the spatial set
into recursive cells whose faces are coordinate graphs. This section
introduces the cells, their faces and the planar examples, together
with the facts about slopes and extensions used in the constructions.
Section~\ref{sec:geometry} constructs skeletons and bounds their number
of cells and their maximum-norm slope. Sections~\ref{u1:sec:prelim}
and~\ref{sec:boxes} turn these bounds into a spectral estimate.

\begin{definition}[Recursive cell; recursive skeleton]\label{u1:def:rskel}
A \emph{recursive $\Lambda$-cell} in dimension $1$ is a bounded open
interval. A recursive $\Lambda$-cell in dimension $d\ge2$ is a set of the
form
\[
\mathcal C=\{x\in\UAR^d:\ \pi_e(x)\in\mathcal C_-,\
\beta(\pi_e(x))<x_e<\tau(\pi_e(x))\},
\]
where $e\in\{1,\dots,d\}$ is a coordinate, $\pi_e$ is the projection
deleting it, $\mathcal C_-$ is a recursive $\Lambda$-cell in dimension
$d-1$, and $\tau,\beta:\UAR^{d-1}\to\UAR$ are $\Lambda$-Lipschitz
($\ell^\infty$) with $\beta<\tau$ on $\mathcal C_-$. A \emph{recursive
$\Lambda$-skeleton} of a bounded measurable $A_0\subset\UAR^d$ is a finite
family of pairwise disjoint recursive $\Lambda$-cells whose union differs
from $A_0$ by a null set.
\end{definition}

The definition allows graphs over coordinate hyperplanes, with the
coordinates in any order, but no rotated charts. The quantity
$S_0$ used later in the planar construction is defined only for planar graph
skeletons.

Cells of this recursive graph form are classical: they are the Lipschitz
cells (``$L$-regular'' or ``regular Lipschitz'' cells) of
\cite{Kurdyka92,KurdykaParusinski06,Parusinski94,Pawlucki2008}, specialized
here to open full-dimensional cells, to Lipschitz bounds taken in the
$\ell^\infty$ norm, to walls extended to all of $\UAR^{d-1}$ (by McShane
extension, Lemma~\ref{u1:lem:mcshane}), and with no definability hypothesis.
The closure properties of Lemma~\ref{u1:lem:rex}(i)--(iii) are immediate for
such cylindrical cells. The face theorem uses the $\ell^\infty$ slope bounds
of Section~\ref{u1:sec:skel-alld}, and Section~\ref{sec:geometry} gives
explicit constructions with such bounds.

Each recursive cell carries, by unfolding the recursion, an ordered list
of at most $2d$ \emph{faces}: the pair $(\tau,\beta)$ at the top level
(normal coordinate $e$), then the faces of $\mathcal C_-$, each a
$\Lambda$-Lipschitz graph in some coordinate $e'$, constant in all
coordinates introduced above it in the recursion (so still
$\Lambda$-Lipschitz as a function on $\UAR^{d-1}$). The \emph{extent} of a
cell is the maximal side of its bounding box.

\begin{lemma}[Face assignment]\label{u1:lem:assign}
Let $\mathcal C$ be a recursive cell in dimension $d$. Then, up to a null
set, $\UAR^d\setminus\mathcal C$ is the disjoint union of at most $2d$
pieces $O_F$, one per face, such that $O_F\subset\{x:\,\sigma_F(x_{e_F}-
G_F(\pi_{e_F}(x)))\ge0\}$ for the face's graph $G_F$, sign $\sigma_F$,
and normal coordinate $e_F$; and $\mathcal C$ is contained in the prism of
each of its faces, of depth at most the extent of $\mathcal C$ and with
tangential window the bounding box of $\pi_{e_F}(\mathcal C)$.
\end{lemma}
\begin{proof}
We argue by induction on $d$. For $d=1$ the complement of an interval is two
half-lines. For $d\ge2$, with $\mathcal C$ as in
Definition~\ref{u1:def:rskel} (say $e=1$),
\[
\UAR^d\setminus\mathcal C
=\{\pi\in\mathcal C_-,\,x_1\ge\tau\}\ \sqcup\
\{\pi\in\mathcal C_-,\,x_1\le\beta\}\ \sqcup\
\bigl(\UAR^{d-1}\setminus\mathcal C_-\bigr)\times\UAR_{x_1},
\]
and the third piece is partitioned by the inductive face assignment of
$\mathcal C_-$, crossed with $\UAR_{x_1}$; each inductive condition
$\sigma(x_{e'}-G'(\cdot))\ge0$ does not involve $x_1$, and $G'$, extended
constantly in $x_1$, is $\Lambda$-Lipschitz on $\UAR^{d-1}$. The prism
containments are immediate from the definitions. The count is
$2+2(d-1)=2d$.
\end{proof}

\begin{lemma}[An open representative with finite boundary content]
\label{u1:lem:skeleton-representative}
Let $\{\mathcal C_\nu\}_{\nu=1}^N$ be a finite recursive
$\Lambda$-skeleton and put $V=\bigcup_\nu\mathcal C_\nu$,
$D=\operatorname{diam}V$, with $D=0$ if $N=0$. Then $V$ is bounded and open, its boundary is
Lebesgue null, and for every $r>0$,
\[
 \bigl|\{x:\operatorname{dist}(x,\partial V)<r\}\bigr|
 \le4dN(1+\Lambda)r(D+2r)^{d-1}.
\]
In particular $\partial V$ has finite upper Minkowski content. Every
measurable set equal to $V$ almost everywhere defines the same spatial
multiplier and the same concentration operator.
\end{lemma}
\begin{proof}
Boundedness and openness follow inductively from the recursive
description and continuity of the globally Lipschitz walls. A boundary
point of a cell whose base projection is interior to the base lies on
one of its two top-level walls. If its base projection lies on the base
boundary, the inductive description places it on a lower-level wall,
extended constantly in the coordinates introduced above that level.
Thus each cell boundary lies in at most $2d$ global coordinate Lipschitz
graphs. Since the union is finite,
$\partial V\subset\bigcup_\nu\partial\mathcal C_\nu$.
Restrict each graph to the corresponding projection box of the cell;
every side of this box has length at most $D$.

For one such graph $x_e=G(y)$ over a box $W$, any point within Euclidean
distance $r$ has tangential coordinate in $W+[-r,r]^{d-1}$ and satisfies
$|x_e-G(y)|<r(1+\Lambda)$, by the maximum-norm Lipschitz bound. Fubini
therefore bounds its tube volume by
$2r(1+\Lambda)(D+2r)^{d-1}$. Summing over at most $2dN$ graphs proves
the estimate. The graphs themselves are null by Fubini, so the same is
true of $\partial V$. Finally, multiplication by characteristic
functions depends only on their almost-everywhere class.
\end{proof}

\begin{lemma}[Examples and closure]\label{u1:lem:rex}
\textup{(i)} Every finite union of boxes admits a recursive $0$-skeleton.
\textup{(ii)} Every $d=2$ graph cell is a recursive cell; hence the box
unions and convex bodies of Lemma~\ref{u1:d2:lem:skelex} and the planar Jordan
domains of Theorem~\ref{u1:d2:thm:transgrid} admit recursive
$\Lambda$-skeletons, with $\Lambda\le1$ in the convex case and, quantitatively,
$\Lambda\le3/2$ in the $C^{1,1}$ case. \textup{(iii)} If $A_0$, $A_0'$ admit recursive
skeletons, so do $A_0\sqcup A_0'$ (disjoint union, $A_0\cap A_0'=
\emptyset$) and $A_0\times A_0'$.
\textup{(iv)} The standard simplex $\Delta^d=\{x_i>0,\ \sum_ix_i<1\}$ is a
\emph{single} recursive cell: $N=1$, $\Lambda=d-1$; every diagonal-affine
image of it with positive diagonal entries is a single recursive cell with a finite, generally different,
constant (Lemma~\ref{u1:lem:diag}). \textup{(v)} Every Euclidean ball $\mathbb B^d$ admits a
recursive $(d-1)$-skeleton with $N\le2^{d-1}d!$; the constant is sharp.
Every axis-aligned ellipsoid $t+\operatorname{diag}(a)\mathbb B^d$, $a_i>0$, admits a
recursive skeleton with the same construction count and the generally
nonsharp bound $\Lambda\le\max_e a_e\sum_{i\ne e}a_i^{-1}$.
\textup{(vi)} Every bounded full-dimensional convex polytope interior is one
recursive cell, with a finite coordinate-flag-dependent constant (classical
Fourier--Motzkin elimination, Theorem~\ref{u1:thm:polytope-cell}).  More
generally, Paw\l ucki's prior theorem gives finite recursive skeletons for
bounded open definable sets, with a slope bound depending only on the
dimension; the number of cells may depend on the set.
\end{lemma}
\begin{proof}
Refining a finite box union to a grid proves (i). A planar graph cell is
an interval sandwich over an interval, proving (ii). Products and
disjoint unions follow by induction on the recursive description:
extend each wall constantly in the added variables, preserving its
maximum-norm Lipschitz bound. The assertions (iv)--(vi) are proved below
in Theorems~\ref{u1:thm:simplex}, \ref{u1:thm:iterated-k},
\ref{u1:thm:polytope-cell}, Proposition~\ref{u1:prop:ellipsoid}, and
Proposition~\ref{u1:prop:pawlucki}.
\end{proof}

\subsection{Planar convex and regular domains}\label{u1:sec:d2case}
The cells constructed here are again bounded by coordinate graphs, up to
a permutation of the coordinates. Rotated charts are used only to select
a protected scale; they do not enlarge the class of allowed cells.

\begin{definition}[Graph cell, $\Lambda$-skeleton]\label{u1:d2:def:skel}
A \emph{graph cell} (over the $x_2$-axis) is a bounded set
\[
\mathcal C=\{x\in\UAR^2:\ x_2\in W,\ \beta(x_2)<x_1<\tau(x_2)\}
\]
where $W=(w_L,w_R)$ is an interval and $\tau,\beta:\UAR\to\UAR$ are
$\Lambda$-Lipschitz with $\beta<\tau$ on $W$; graph cells over the
$x_1$-axis are images of such sets under the axis swap. Its \emph{faces}
are the top graph $(\tau,W)$, the bottom graph $(\beta,W)$, and the two
coordinate walls $x_2=w_L$ and $x_2=w_R$ (constant graphs over the other
axis). Its face-window lengths are $|W|,|W|$ for the two graph faces and
$H:=\sup_W\tau-\inf_W\beta$ for each of the two coordinate walls. Its
\emph{extent} is $\max\{|W|,H\}$, the largest side of its bounding box.
The normal depth of a graph face is bounded by $\sup_W(\tau-\beta)\le H$.
A \emph{$\Lambda$-skeleton} of a bounded measurable $A_0$ is a finite
family $\{\mathcal C_\nu\}_{\nu=1}^{N}$ of pairwise disjoint graph cells
with Lipschitz constant $\le\Lambda$ such that
$|A_0\,\triangle\,\bigcup_\nu\mathcal C_\nu|=0$. We write $S_0$ for the sum of coordinate face-window lengths:
each cell contributes twice its base length and twice its bounding-box
height $H$. These are window lengths, not graph arclengths.
\end{definition}

\begin{lemma}[Examples]\label{u1:d2:lem:skelex}
The following admit $\Lambda$-skeletons with the stated data.
\begin{enumerate}
\item[(i)] A finite union of axis-parallel boxes: refine to a grid
partition and discard its null parts; every remaining open grid box is a graph
cell with $\Lambda=0$.
The number $N$ is bounded by the combinatorics of the union, and
$S_0\le4N\operatorname{diam}A_0$.
\item[(ii)] A bounded convex set $A_0$ with nonempty interior: a skeleton with $\Lambda\le1$ and
$N\le7$, $S_0\le28\,\operatorname{diam}A_0$.
\end{enumerate}
\end{lemma}

\begin{proof}
For (i), refine to a grid partition. Each coordinate projection of
every retained grid box has length at most $\operatorname{diam}A_0$,
so each cell contributes at most $4\operatorname{diam}A_0$ to $S_0$.
Summing gives the stated bound. For (ii), replace $A_0$ by its closure; this
changes $A_0$ by a null set and changes neither its interior nor its diameter.
Let $[m,M]$ be the projection of $A_0$ to the
$x_2$-axis and write $\partial A_0$ over $(m,M)$ as an upper concave graph
$g_+$ and a lower convex graph $g_-$. Extend $g_\pm$ continuously to $[m,M]$. At a nondifferentiability
point use the whole interval of supporting slopes. For each of
$g_+$ and $g_-$ the set of points having a supporting slope of modulus at most
$1$ is an interval, possibly empty or a single point. On each component of its
complement in $(m,M)$ either all supporting slopes exceed $1$ or all are less
than $-1$. There the function is strictly monotone and its secant slopes have
modulus greater than $1$; consequently its inverse on the range of
that component is $1$-Lipschitz. Endpoints of the resulting slabs are
immaterial up to null sets.

Overlay the endpoints of the two shallow-slope intervals. In a slab where
both graphs are shallow, the whole sandwich is a graph cell over the
$x_2$-axis. In a \emph{mixed} slab, say $J=(a,b)$ with $g_-$ shallow and $g_+$
steep increasing, cut along the slope-one line
$\lambda(x_2):=g_+(a)+(x_2-a)$. Since $g_+$ has slope at least $1$ on $J$
and $g_-$ has slope at most $1$ there, $g_-(x_2)\le g_-(a)+(x_2-a)\le
\lambda(x_2)\le g_+(x_2)$ on $J$. The part below the line,
$\{x_2\in J,\ g_-(x_2)<x_1<\lambda(x_2)\}$, is a graph cell over $x_2$ with
$\Lambda\le1$, unless it is empty, in which case it is discarded: $\lambda-g_-$ is
nonnegative, concave and nondecreasing on $J$, so it vanishes either
identically or nowhere. The part above
the line is, after swapping the axes,
$\{x_1\in(g_+(a),g_+(b)),\ g_+^{-1}(x_1)<x_2<\min\{b,\,a+x_1-g_+(a)\}\}$: the
condition $x_1<g_+(x_2)$ is $x_2>g_+^{-1}(x_1)$ because $g_+$ is increasing,
the condition $x_1>g_-(x_2)$ is implied by $x_1>\lambda(x_2)\ge g_-(x_2)$, and
$x_1>\lambda(x_2)$ is $x_2<a+x_1-g_+(a)$. Both walls are $1$-Lipschitz ($g_+^{-1}$
because $g_+$ is steep; a minimum of a constant and an affine function of
slope one), so this is a graph cell over the $x_1$-axis with $\Lambda\le1$.
(A horizontal cut at the level $g_+(a)$ is not
admissible: the lower graph may rise above that level inside the slab.) The
other mixed cases follow by reflections.

Next, both boundary graphs may be
steep in the same direction. After swapping the coordinate axes their
inverses are $1$-Lipschitz. If both graphs are increasing, the swapped cell
has boundary functions
\[
\tilde\beta(x_1)=\max\{a,\,g_+^{-1}(x_1)\},\qquad
\tilde\tau(x_1)=\min\{b,\,g_-^{-1}(x_1)\};
\]
if both are decreasing, interchange $g_+$ and $g_-$ in these formulas. The
inverses are clamped to their endpoint values outside their natural ranges.
Maxima and minima with constants preserve the $1$-Lipschitz constant, and
the set on which $\tilde\beta<\tilde\tau$ is precisely the projection of the
convex slab. Hence the entire both-steep slab is one graph cell over the
$x_1$-axis.

Finally, the two graphs may be steep in opposite directions. After reflecting
the $x_2$-axis if necessary, $g_+$ is increasing and $g_-$ is decreasing on the
slab $J=(a,b)$. With the inverses clamped to their endpoint values as above,
the slab is the single graph cell
\[
\bigl\{x_1\in(g_-(b),g_+(b)),\
\max\{a,\,g_+^{-1}(x_1),\,g_-^{-1}(x_1)\}<x_2<b\bigr\}
\]
over the $x_1$-axis, with $1$-Lipschitz walls. In all cases, walls defined
only on a base interval are extended to $\UAR$ by Lemma~\ref{u1:lem:mcshane}.

The two shallow-slope intervals have at
most four endpoints, so there are at most five slabs. At most two of them are
mixed, because the symmetric difference of two intervals has at most two
components. A mixed slab contributes at most two nonempty cells and every
other slab at most one, so $N\le5+2=7$. The cells are open and agree with
$A_0$ up to a null set, so they lie in its interior.

Every coordinate projection of every constructed cell has length at most
$D:=\operatorname{diam}A_0$. Thus each cell contributes at most $4D$ to
$S_0$. The proved bound $N\le7$ gives $S_0\le28D$.
\end{proof}

\begin{theorem}[Translated-grid skeletons for planar Jordan domains]
\label{u1:d2:thm:transgrid}
Let $\Omega\subset\UAR^2$ be a bounded Jordan domain whose boundary is a
compact embedded regular $C^1$ curve. For every $\Lambda>1$, $\Omega$ admits
a finite $\Lambda$-skeleton.

Quantitatively, suppose $\Gamma=\partial\Omega$ is $C^{1,1}$, has perimeter
$P$, and put $D=\UAdiam\Omega$. Assume its arclength parametrization $\gamma$
satisfies $\UALip(\gamma')\le K$ for some $K>0$ and $\operatorname{reach}(\Gamma)\ge\rho>0$;
in particular, $\gamma'$ is absolutely continuous and $|\gamma''|\le K$ a.e.
Set $r=\min\{\rho,K^{-1}\}$ and $h=r/256$. Then there is a $3/2$-skeleton
with
\begin{equation}\label{u1:d2:eq:transgrid}
N\le\Bigl(\frac{256D}{r}+2\Bigr)^2+\frac{2048P}{r},\qquad
S_0\le\frac{r}{64}N .
\end{equation}
Every cell has extent at most $h$. The Euclidean length of all cell
boundaries, counted with multiplicity, is less than $6hN$; the distinct
internal interfaces have length at most $3hN$.
\end{theorem}

\begin{proof}
We first construct a coordinate graph with a surrounding buffer. For the qualitative claim,
at each $p\in\Gamma$ choose the coordinate having the larger component of
the unit tangent. The inverse function theorem and embeddedness give a
rectangle $U_p$ in which $\Gamma$ is exactly one coordinate graph; by
continuity of the tangent it has slope less than $\Lambda$ after shrinking.
Choose a core $V_p\Subset U_p$ with a positive graph buffer. Finitely many
cores cover $\Gamma$, so there is $h_*>0$ such that every closed $h_*$-square
meeting $\Gamma$ lies in one corresponding $U_p$, and its whole base interval
is covered by that graph. The continuous inward normal labels one fixed
local graph side.

For the quantitative claim take an open square $Q$ of side $h=r/256$ and
$p=\gamma(s_0)\in\Gamma\cap Q$. If $q\in\Gamma\cap Q$, the reach metric-distortion
inequality of \cite[Theorem~1 and Lemma~3]{BLW} (for points of a set of reach $\rho$ at Euclidean
distance less than $2\rho$) gives
\[
d_\Gamma(p,q)\le2\rho\arcsin\frac{|p-q|}{2\rho}\le2\sqrt{\tfrac23}\,h<2h,
\]
where we used $|p-q|\le\sqrt2h$ and $\arcsin t\le2t/\sqrt3$ for
$t\le1/2$. Thus every boundary point in $Q$ lies on the arclength arc
$|s-s_0|<2h$. Because $\int_0^P\gamma'(s)\,ds=0$, some unit tangent has
nonpositive scalar product with $\gamma'(s_0)$. Choose its shorter
arclength separation, at most $P/2$. The Lipschitz bound gives
$\sqrt2\le KP/2$, hence $P\ge2\sqrt2/K>8h$.
Thus
there is no periodic ambiguity in the larger arc. On $|s-s_0|\le4h$, the
tangent turns by at most $4Kh\le1/64$. Choosing its larger coordinate
component gives a strictly monotone coordinate projection, a graph across
the entire base of $Q$, and slope at most
\[
\tan\Bigl(\frac\pi4+\frac1{64}\Bigr)<\frac32 .
\]
Its projection extends more than $2h$ on either side of $p$. Since every
point of $\Gamma\cap Q$ lies on the arc $|s-s_0|<2h$, $\Gamma\cap Q$ is
contained in this single graph, and no remote branch of $\Gamma$ meets $Q$.

Next choose the grid translation. For an arclength parametrization $\gamma=(x,y)$, the open set
$\{s:x'(s)\ne0\}$ is a countable union of intervals on which $x$ is
strictly monotone. Change of variables on these intervals gives the
one-dimensional counting formula. The image of $\{x'=0\}$ has measure
zero: for every $\eta>0$, cover this compact set by the open set
$\{|x'|<\eta\}$ and sum the lengths of the images of its interval
components to obtain at most $\eta P$. Let $\eta\downarrow0$.
Tonelli therefore gives
\[
\int_0^h\sum_k\#x^{-1}(a+kh)\,da=\int_0^P|x'(s)|\,ds\le P,
\]
and the analogous identity for $y$. Hence one can choose offsets with finite
vertical and horizontal incidence counts $I_x,I_y$ satisfying
$I_x,I_y\le2P/h$. Choose the horizontal offset while avoiding the finitely
many residues of the already selected vertical incidences. Then no grid
vertex lies on $\Gamma$ and
\begin{equation}\label{u1:d2:eq:incidence}
I:=I_x+I_y\le4P/h .
\end{equation}

We now construct the cells without assuming $\Gamma\cap Q$ is
connected. Suppose the protected graph is $y=f(x)$, the square is
$Q=(a,a+h)\times(b,b+h)$, and the inward side is above. Put
\[
U=\{x\in(a,a+h):\ f(x)<b+h\}.
\]
The zero set $f=b+h$ consists of finitely many top-edge incidences, so $U$
is a finite union of intervals $J$. For each component take the graph cell
\[
\{(x,y):\ x\in J,\ \max\{b,f(x)\}<y<b+h\}.
\]
Every such connected region limits on the protected graph: otherwise $J$
would be the full base, $f<b$ there, and $Q$ would not meet $\Gamma$. It
contains no boundary point, and its graph contact is on the inward side;
Jordan separation therefore puts the whole region in $\Omega$. The
opposite-side components are exterior. If the inward side is below, use the
components of $\{f>b\}$ and top face $\min\{b+h,f\}$; swap axes for
$x=f(y)$. Maxima and minima with constants preserve the Lipschitz bound, and
McShane extension (Lemma~\ref{u1:lem:mcshane}) supplies globally defined faces.

Open grid squares are disjoint. A square whose interior misses $\Gamma$ is
wholly inside or outside, and an inside square is one box cell. Omitting the
grid lines costs a null set. Since $\Omega$ lies in a square of side $D$, at
most
\[
M=(\lceil D/h\rceil+1)^2\le\Bigl(\frac{256D}{r}+2\Bigr)^2
\]
grid squares can meet $\Omega$. Give each one a baseline cell; every
additional interval is charged to an active-edge incidence, and every
nonvertex incidence is charged at most twice. By \eqref{u1:d2:eq:incidence},
$N\le M+2I\le M+8P/h$, which is \eqref{u1:d2:eq:transgrid}. Each cell has base
and depth at most $h$, so its face sum is at most $4h$. Its Euclidean
boundary length is at most $(\sqrt{13}+2)h<6h$. Positive-length internal
faces lie on grid edges and are paired with the adjacent square; interval
endpoints at the active level have zero gap. This proves the interface
bound. Repeating the same argument with the protected scale $h_*$ proves
the qualitative assertion.
\end{proof}

\begin{remark}[Chart data and the limitation of a fixed grid]
\label{u1:d2:rem:gridfail}
Take a finite rotated $C^{1,1}$ graph atlas over intervals, with a common
buffer $\delta>0$ such that $\Gamma\cap B_\delta(p)$ lies in one chart for
each $p\in\Gamma$, and put
\[
 C_*=\max\left\{\frac{\UAdiam\Gamma}{\delta^2},
                  \max_k\|f_k''\|_{L^\infty}\right\}.
\]
Such protected charts are used in \cite[Lemma~2.13]{Scholtes}. Taylor's
formula in a common chart gives
$|n_p\cdot(q-p)|\le C_*|q-p|^2$ for $|p-q|<\delta$; for the remaining
pairs the same inequality follows from $|n_p\cdot(q-p)|\le\UAdiam\Gamma$.
If a point $x$ has two distinct nearest points $p,q$ on $\Gamma$, then
$x-p$ is normal to $\Gamma$ and equality of the two squared distances
gives
\[
 |q-p|^2=2(x-p)\cdot(q-p)
       \le2|x-p|C_*|q-p|^2.
\]
Hence $\operatorname{reach}(\Gamma)\ge(2C_*)^{-1}$. The curvature formula
in each chart gives $\UALip(\gamma')\le\max_k\|f_k''\|_\infty\le C_*$, so $K=C_*$
is admissible. Thus one may
use $h=(512C_*)^{-1}$ in Theorem~\ref{u1:d2:thm:transgrid}, obtaining
\[
 N\le(512C_*D+2)^2+4096C_*P,\qquad S_0\le\frac{N}{128C_*}.
\]
The global buffer $\delta$ is essential, because curvature alone does
not control a narrow nonlocal neck.

A fixed grid need not give the required cell count. Graphs $a+m^{-2}\sin(mx)$ have uniformly
bounded second derivative and arbitrarily many crossings of a specially
aligned edge, so $\Gamma\cap Q$ need not be connected; inserting such a graph
as one side of a rounded rectangle gives a family of $C^{1,1}$ Jordan domains
with curvature bound, reach, perimeter and area bounded uniformly in $m$ for
which the number of components of $\Omega\cap Q$, for a fixed aligned grid
square $Q$, grows linearly in $m$. So one cannot assume
that each grid square meets $\Gamma$ in a single separating arc, or
that $\Omega\cap Q$ is a union of at most three graph cells.
The proof above needs neither assumption: it chooses a generic
translation by the area formula and splits every remaining active-edge
crossing.
\end{remark}

\begin{remark}\label{u1:d2:rem:scaling}
If $\{\mathcal C_\nu\}$ is a $\Lambda$-skeleton of $A_0$ with data
$(N,S_0)$, then $\{c\,\mathcal C_\nu\}$ is a $\Lambda$-skeleton of $cA_0$
with data $(N,cS_0)$: Lipschitz constants are dilation invariant. All
extents scale by $c$ and are at most $c\,d_0$, $d_0=\operatorname{diam}A_0$.
In any dimension, dilation by $c>0$ likewise preserves the cell count and slope
bound of a recursive $\Lambda$-skeleton (Definition~\ref{u1:def:rskel}) and
multiplies all extents by $c$. In dimension one this is clear; for $d\ge2$, if
$\mathcal C=\{\pi_e\in\mathcal C_-,\ \beta<x_e<\tau\}$ then
$c\,\mathcal C=\{\pi_e\in c\,\mathcal C_-,\ c\beta(\cdot/c)<x_e<
c\tau(\cdot/c)\}$, and $x'\mapsto c\tau(x'/c)$ has the same
$\ell^\infty$-Lipschitz constant as $\tau$; the recursion depth is
unchanged. This is the form used in the proof of
Theorem~\ref{u1:thm:main}.
\end{remark}

\subsection{Slopes and extension}\label{u1:sec:skel-alld}
The coordinate graph in Definition~\ref{u1:def:rskel} will also be written
\begin{equation}\label{u1:eq:cell}
 \mathcal C=\{x:\pi_e x\in\mathcal C_-,\
                 \beta(\pi_e x)<x_e<\tau(\pi_e x)\}.
\end{equation}
None of the geometric constructions uses a concentration estimate. The
planar convex decomposition above provides the bases for the $C^1$
construction in three dimensions, and iterating the quadratic
construction provides the bases for the ball in every dimension.

\subsubsection{Maximum-norm slopes, extension and base splitting}\label{u1:sec:skel-prelim}

\begin{lemma}[$\ell^\infty$ slope of a graph]\label{u1:lem:linf}
Let $U\subset\UAR^{m}$ be nonempty, open and convex and $f\in C^1(U)$. The least
$\Lambda\in[0,\infty]$ with
$|f(y)-f(z)|\le\Lambda\UAnorm{y-z}_\infty$ for all distinct $y,z\in U$ equals
$\sup_{x\in U}\UAnorm{\nabla f(x)}_1$. In particular, if $H=\{y\in\UAR^m:\ n\cdot y=c\}$
is a hyperplane with unit normal $n$ and $n_e\ne0$, and we write $H$ as the graph
$y_e=G(y^{(e)})$ over the deleted coordinate $y^{(e)}=(y_i)_{i\ne e}$, then $G$ is
affine with
\begin{equation}\label{u1:eq:hyperslope}
\UAnorm{\nabla G}_1=\frac{\UAnorm{n}_1-|n_e|}{|n_e|},
\qquad
\min_{e:\,n_e\ne0}\UAnorm{\nabla G}_1=\frac{\UAnorm{n}_1}{\UAnorm{n}_\infty}-1 .
\end{equation}
\end{lemma}
\begin{proof}
The dual norm of $\ell^\infty$ is $\ell^1$, so $|\nabla f(x)\cdot v|\le
\UAnorm{\nabla f(x)}_1\UAnorm v_\infty$ with equality at $v=\operatorname{sign}\nabla
f(x)$; integrating along segments (available by convexity of $U$) gives
$|f(y)-f(z)|\le(\sup\UAnorm{\nabla f}_1)\UAnorm{y-z}_\infty$, and testing near a point
$x$ with $v=\operatorname{sign}\nabla f(x)$ shows the constant is not smaller. For
the hyperplane, $G(y^{(e)})=(c-\sum_{i\ne e}n_iy_i)/n_e$, so
$\partial G/\partial y_i=-n_i/n_e$ and $\UAnorm{\nabla G}_1=\sum_{i\ne
e}|n_i|/|n_e|=(\UAnorm n_1-|n_e|)/|n_e|$; this decreases as $|n_e|$ grows, so the
minimum is at $e=\arg\max_i|n_i|$, giving $\UAnorm n_1/\UAnorm n_\infty-1$.
\end{proof}

\begin{lemma}[McShane extension]\label{u1:lem:mcshane}
If $f$ is $\Lambda$-Lipschitz ($\ell^\infty$) on a nonempty $S\subset\UAR^{m}$, then
$\tilde f(x):=\inf_{y\in S}\bigl[f(y)+\Lambda\UAnorm{x-y}_\infty\bigr]$ is
$\Lambda$-Lipschitz ($\ell^\infty$) on all of $\UAR^{m}$ and $\tilde f|_S=f$.
\end{lemma}
\begin{proof}
Each $x\mapsto f(y)+\Lambda\UAnorm{x-y}_\infty$ is $\Lambda$-Lipschitz; an infimum of
$\Lambda$-Lipschitz functions that is finite at one point is $\Lambda$-Lipschitz.
For $x\in S$, $\tilde f(x)\le f(x)$ (take $y=x$) and $\tilde f(x)\ge f(x)$ by the
Lipschitz bound $f(y)\ge f(x)-\Lambda\UAnorm{x-y}_\infty$.
\end{proof}

McShane extension takes a face defined and $\Lambda$-Lipschitz on a base
\emph{cell} to one defined on all of $\UAR^{m}$, as \eqref{u1:eq:cell} requires. The cell
depends only on the values of $\tau,\beta$ on $\UACell_-$, where $\tilde f=f$, so it is
unchanged.

\begin{lemma}[Splitting a sandwich over a base skeleton]\label{u1:lem:split}
Let $m\ge1$, $d=m+1$ and $1\le e\le d$. Let $\tau,\beta:\UAR^{m}\to\UAR$ be
$\Lambda$-Lipschitz with $\beta<\tau$ on a bounded measurable
set $K\subset\UAR^m$, and let $\{E_1,\dots,E_M\}$ be a recursive $\Lambda'$-skeleton
of $K$ with $E_j\subset K$ for every $j$ (so that $\beta<\tau$ holds on each
base cell, as Definition~\ref{u1:def:rskel} requires; this is automatic in every
application below, where the base cells are constructed inside $K$). Then
$\{\,\{x:\ \pi_e(x)\in E_j,\ \beta<x_e<\tau\}\,\}_{j=1}^M$
is a family of pairwise disjoint recursive $\max(\Lambda,\Lambda')$-cells whose
union equals $\{x:\ \pi_e(x)\in K,\ \beta<x_e<\tau\}$ up to a null set.
\end{lemma}
\begin{proof}
Each listed set is of the form \eqref{u1:eq:cell} with base cell $E_j$ (recursive by
hypothesis) and the same $\tau,\beta$ (Lipschitz constant $\le\max(\Lambda,\Lambda')$
overall); disjointness of the $E_j$ and $|K\triangle\bigcup E_j|=0$ give
disjointness of the sandwiches and the stated union up to a null set (the fibres
over the null set have finite $x_e$-length, hence contribute a $d$-null set). This
is the mechanism already used for products in Lemma~\ref{u1:lem:rex}(iii).
\end{proof}

\section{Sharp slopes and constructive decompositions}\label{sec:geometry}
We now determine the optimal coordinate slope of the simplex and the
ball and construct skeletons attaining it. The lower bounds use only
the essential boundary $\partial^*E$ of a set $E$, the set of points at
which both $E$ and its complement have positive upper density. The constructions use the maximum-norm gradient
formula, McShane extension and base splitting of
Section~\ref{u1:sec:skel-alld}. We then treat ellipsoids, polytopes,
definable sets and $C^1$ convex bodies in three dimensions, and state
what remains open for general convex bodies.

\subsection{\texorpdfstring{The sharp lower bound: $\Lambda\ge d-1$}{The sharp lower bound: Lambda >= d-1}}\label{u1:sec:lower}

\begin{theorem}[Flat facets force their diagonal slope]\label{u1:thm:lower}
Let $A_0\subset\UAR^d$ be bounded and measurable, and suppose its \emph{essential}
boundary $\partial^*A_0$ contains a measurable subset $\Sigma$
of positive $(d-1)$-dimensional measure lying in a hyperplane with unit normal
$n$. Then every recursive $\Lambda$-skeleton of $A_0$ satisfies
$\Lambda\ge\UAnorm n_1/\UAnorm n_\infty-1$. In particular the standard simplex
$\Delta^d$ (facet in $\{\sum x_i=1\}$, $n\propto(1,\dots,1)$) forces
$\Lambda\ge d-1$.

The essential boundary is the right notion here: a skeleton is defined only up to
a null modification of $A_0$, so for $d\ge2$ a hypothesis on the topological boundary would be
false. (Take $A_0=(0,1)^d\setminus\{\sum x_i=d/2\}$: its topological boundary
contains a positive-measure flat piece with $n\propto(1,\dots,1)$, yet
$\{(0,1)^d\}$ is a recursive $0$-skeleton of it.) For $d\ge2$ the Euclidean ball
$\UAball^d$ has no flat facet and so is \emph{not} an instance of this theorem; that
$\UAball^d$ forces $\Lambda\ge d-1$ is proved separately, by a limiting argument,
in Corollary~\ref{u1:cor:ball-lower}.
\end{theorem}
\begin{proof}
If $\UAnorm n_1/\UAnorm n_\infty-1=0$, the assertion follows from
$\Lambda\ge0$. We may therefore assume the induced graph gradient is nonzero.

First, the essential boundary is covered by faces: the cells are open and
pairwise disjoint with $|A_0\triangle\bigcup_\nu\UACell_\nu|=0$, so
$\partial^*A_0\subset\bigcup_\nu\partial\UACell_\nu$ up to an
$\mathcal H^{d-1}$-null set, and unfolding Definition~\ref{u1:def:rskel} gives
$\partial\UACell\subset\bigcup_F\mathrm{graph}(G_F)$. (This is a statement about
$\partial^*A_0$; Lemma~\ref{u1:lem:assign} is the different, $d$-dimensional
statement that $\UAR^d\setminus\UACell$ splits into $\le2d$ face pieces.) Thus
$\partial^*A_0$ is, up to a null set,
contained in the union of the faces of the finitely many cells; each face is a $\Lambda$-Lipschitz
graph $x_{e_F}=G_F(\pi_{e_F})$ over some axis $e_F$. Since $\Sigma$ has positive
$(d-1)$-measure, some face $F$ meets $\Sigma$ in a set $P$ of positive
$(d-1)$-measure.
(Necessarily $n_{e_F}\ne0$: if $n_{e_F}=0$, the projection off $x_{e_F}$
carries the hyperplane, hence $P$, into a null set of $\UAR^{d-1}$, while the
graph map is bi-Lipschitz and carries the positive-measure set $P$ to a
projection of positive measure --- a contradiction.)
On $P$, the graph of $F$ lies in the hyperplane containing $\Sigma$, so $G_F$ agrees
there with the affine graph $G_\Sigma$ of the hyperplane over the axis $e_F$; by
Lemma~\ref{u1:lem:linf}, $G_\Sigma$ has constant gradient $g$ with $\UAnorm g_1=
(\UAnorm n_1-|n_{e_F}|)/|n_{e_F}|\ge\UAnorm n_1/\UAnorm n_\infty-1$.

It remains to see that agreement on a positive-measure set forces
$\Lambda\ge\UAnorm g_1$. Let $\Pi P\subset\UAR^{d-1}$ be the projection of $P$ off
$x_{e_F}$ (a bijection on the graph), of positive $(d-1)$-measure. By the Steinhaus
difference theorem, $\Pi P-\Pi P$ contains a ball around $0$; hence for all small
$\delta>0$ there are $a,b\in\Pi P$ with $a-b=\delta\,\operatorname{sign}(g)$. Then
\[
\Lambda\ \ge\ \frac{|G_F(a)-G_F(b)|}{\UAnorm{a-b}_\infty}
=\frac{|g\cdot(a-b)|}{\UAnorm{a-b}_\infty}
=\frac{\delta\,\UAnorm g_1}{\delta}=\UAnorm g_1
\ \ge\ \frac{\UAnorm n_1}{\UAnorm n_\infty}-1 .
\]
For the simplex, $n=(1,\dots,1)/\sqrt d$ gives $\UAnorm n_1/\UAnorm n_\infty=d$, so
$\Lambda\ge d-1$.
\end{proof}

\begin{corollary}[Smooth bodies with a diagonal normal]\label{u1:cor:ball-lower}
If $A_0$ is a convex body whose Gauss map attains the direction
$n^\star=(1,\dots,1)/\sqrt d$ at a boundary point $p^\star$ where $\partial A_0$ is
differentiable, then every recursive $\Lambda$-skeleton has $\Lambda\ge d-1$. This
applies to $\UAball^d$ (and every ellipsoid, and every smooth convex body).
\end{corollary}
\begin{proof}
First we show that normals near $n^\star$ occur on a set of positive measure.
Let $K$ be the closure of $A_0$; it has the same interior and boundary and
differs from $A_0$ by a null set. The topological and essential boundaries of
$A_0$ coincide: at a point $p\in\partial K$ the complement of $K$ contains an open
half-space with $p$ on its boundary, and $K$ contains the convex hull of $p$ and
an interior ball. The unit-normal graph of $K$ is closed: if
$p_j\to p$ in $\partial K$, $n_j\to n$ are unit supporting normals, then
$n_j\cdot(x-p_j)\le0$ for every $x\in K$ passes to
$n\cdot(x-p)\le0$. At $p^\star$, differentiability makes the unit normal
unique. Consequently, for every $\eta>0$, all unit supporting normals at
boundary points sufficiently close to $p^\star$ lie within $\eta$ of
$n^\star$; otherwise compactness of the unit sphere gives a contradiction.
A sufficiently small boundary neighborhood has positive
$\mathcal H^{d-1}$-measure: the boundary of a full-dimensional convex body
is locally a Lipschitz graph over a supporting tangent plane, and its
projection contains an open $(d-1)$-dimensional ball. Removing the null
set of nondifferentiability points leaves positive measure. The finitely
many skeleton faces cover this set, so one face meets it in positive
measure. Projection along that face's graph axis preserves positive
measure, and the Lebesgue density theorem then supplies the point used
below.
The faces cover $\partial A_0$ up to an $\mathcal H^{d-1}$-null set (as in
Theorem~\ref{u1:thm:lower}), and the boundary of a convex body is differentiable
$\mathcal H^{d-1}$-a.e. Fix $\eta>0$. Hence there are a face $F$, an axis
$e=e_F$, and a boundary point $q\in F\cap\partial A_0$ at which
$\partial A_0$ is differentiable with $\UAnorm{n(q)-n^\star}<\eta$, such that
$p:=\pi_e(q)$ is a Lebesgue density point of the projected agreement set
$E:=\pi_e\{x\in F\cap\partial A_0\}$ (which has positive measure; and
$n_e(q)\ne0$ after shrinking $\eta$, since $n^\star_e=d^{-1/2}\ne0$). Near
$q$ write $\partial A_0$ as the graph $x_e=G(\pi_e(x))$. Since $G_F$ is
continuous and $G_F(p)=q_e$, we have $G_F=G$ on the part of $E$ in a small
neighborhood of $p$; replace $E$ by this part, which still has density point $p$.
Also $G$ is differentiable at $p$ with gradient $g$,
\[
\UAnorm g_1=\frac{\UAnorm{n(q)}_1-\UAabs{n_e(q)}}{\UAabs{n_e(q)}}
\ \ge\ \frac{\UAnorm{n(q)}_1}{\UAnorm{n(q)}_\infty}-1
\]
by Lemma~\ref{u1:lem:linf}. If $g=0$ there is nothing to prove; otherwise set
$v:=\delta\operatorname{sign}(g)$, $\UAnorm v_\infty=\delta$. Since $p$ is a
density point of $E$, for all small $\delta$ the set
$E\cap(E-v)\cap B_\infty(p,2\delta)$ is nonempty: each of the two relative
complements in $B_\infty(p,2\delta)$ has measure $o(\delta^{d-1})$, while
$\UAabs{B_\infty(p,2\delta)}\asymp\delta^{d-1}$. Pick $a$ in it, so
$a,a+v\in E$ with $\UAnorm{a-p}_\infty\le2\delta$. Differentiability of $G$ at
$p$ gives $\UAabs{G(a+v)-G(a)-g\cdot v}\le6\delta\,\eta_1(3\delta)$ with
$\eta_1(r)\to0$ as $r\to0$, whence
\[
\Lambda\ \ge\ \frac{\UAabs{G_F(a+v)-G_F(a)}}{\UAnorm v_\infty}
\ \ge\ \UAnorm g_1-6\eta_1(3\delta)
\ \ge\ \frac{\UAnorm{n(q)}_1}{\UAnorm{n(q)}_\infty}-1-6\eta_1(3\delta).
\]
Let $\delta\downarrow0$, then $\eta\downarrow0$:
$\Lambda\ge\UAnorm{n^\star}_1/\UAnorm{n^\star}_\infty-1=d-1$. For $\UAball^d$ the
normal at $x$ is $x$ itself, and $n^\star\in\partial\UAball^d$.
\end{proof}

\begin{corollary}[$\Lambda\le\tfrac32$ is impossible for $d\ge3$; the sharp constant]
\label{u1:cor:no32}
For every $d\ge3$, $d-1\ge2>\tfrac32$, so no recursive skeleton of $\Delta^d$ or
$\UAball^d$ meets the target $\Lambda\le\tfrac32$. The sharp value is $\Lambda=d-1$: it is forced (above), and it is attained
(Theorem~\ref{u1:thm:simplex}, Theorem~\ref{u1:thm:iterated-k}) for $\Delta^d$ and $\UAball^d$ in every dimension; the
ball construction count is at most $2^{d-1}d!$. At
$d=2$ it reads $\Lambda\ge1$, matching --- and proving optimal --- the planar
benchmark $\Lambda\le1$ of Lemma~\ref{u1:d2:lem:skelex}(ii). The value $\tfrac32$ is
the planar $C^{1,1}$ constant of Theorem~\ref{u1:d2:thm:transgrid}; it is not the
convex constant in any dimension.
\end{corollary}

\subsection{The orthant--max decomposition and the ball}\label{u1:sec:ball}

The simplex has a direct one-cell representation.

\begin{theorem}[The standard simplex is one recursive cell]\label{u1:thm:simplex}
For every $d\ge1$, $\Delta^d=\{x:\ x_i>0,\ \sum_{i=1}^dx_i<1\}$ is a single
recursive $(d-1)$-cell. The largest face Lipschitz constants at the successive levels of the recursion are
$d-1,d-2,\dots,1,0$; hence $N=1$ and $\Lambda=d-1$, which is optimal by
Theorem~\ref{u1:thm:lower}.
\end{theorem}
\begin{proof}
Induct on $d$. For $d=1$, $\Delta^1=(0,1)$ is an interval. For $d\ge2$ take $e=d$:
$\pi_d(\Delta^d)=\{x'\in\UAR^{d-1}:\ x_i>0,\ \sum_{i<d}x_i<1\}=\Delta^{d-1}$, and over
$x'\in\Delta^{d-1}$,
\[
\Delta^d=\bigl\{(x',x_d):\ x'\in\Delta^{d-1},\ \beta(x')<x_d<\tau(x')\bigr\},\qquad
\beta\equiv0,\quad \tau(x')=1-\textstyle\sum_{i<d}x_i .
\]
Here $\beta$ is $0$-Lipschitz, $\tau$ is affine with $\UAnorm{\nabla\tau}_1=d-1$, both
are defined on all of $\UAR^{d-1}$, and $\beta<\tau$ on $\Delta^{d-1}$ since
$1-\sum_{i<d}x_i>0$ there. The base $\Delta^{d-1}$ is a recursive cell by induction,
with top face $1-\sum_{i<d-1}x_i$ of constant $d-2$, and so on. The maximum face
constant is $d-1$.
\end{proof}

\medskip
For the ball we use a decomposition by the dominant \emph{position} coordinate.

\begin{definition}[Orthant--max cells]\label{u1:def:orthmax}
For $d\ge2$, $e\in\{1,\dots,d\}$ and $s\in\{+,-\}$ set
\[
V_e^{s}=\Bigl\{x\in\UAball^d:\ s\,x_e>\max_{i\ne e}|x_i|\Bigr\}.
\]
Here $\UAball^d$ is the open unit ball.
\end{definition}

\begin{theorem}[The ball]\label{u1:thm:ball}
Let $d\ge2$ and $D=\{x'\in\UAR^{d-1}:\ |x'|^2+\UAnorm{x'}_\infty^2<1\}$,
$\tau(x')=\sqrt{1-|x'|^2}$, $\beta(x')=\UAnorm{x'}_\infty$. (The letter $D$ is
local to this subsection and the two after it, and is unrelated to the depth
parameter $D=1/p$ of Section~\ref{u1:sec:face} and to the diameter $D$ of
Section~\ref{u1:sec:d2case};
Proposition~\ref{u1:prop:reduce} writes $D^{(d)}$ for this same set.)
\begin{enumerate}[label=\textup{(\roman*)}]
\item $\{V_e^s\}_{e,s}$ is a partition of $\UAball^d$ up to a null set (the ties
$\{|x_e|=\max_{i}|x_i|$ attained twice$\}$).
\item After the reflection $x_e\mapsto-x_e$ when $s=-$ and the permutation sending
$e$ to the last coordinate, $V_e^s=\{x'\in D,\ \beta(x')<x_d<\tau(x')\}$. Here $D$ is
a bounded open convex set; $\tau$ has $\ell^\infty$-Lipschitz constant exactly $d-1$ on $D$;
$\beta$ has constant $1$; and $\beta<\tau$ on $D$.
\item Consequently, if $\{E_m\}_{m=1}^M$ is a recursive $\Lambda'$-skeleton of
the set $D$ with $E_m\subset D$, then $\UAball^d$ has a recursive skeleton with
\[
N\le2dM,\qquad\Lambda=\max(d-1,\Lambda').
\]
Thus this construction attains the sharp value $d-1$ provided
$\Lambda'\le d-1$. For $d=3$, $D\subset\UAR^2$ is a
bounded open planar convex set, so Lemma~\ref{u1:d2:lem:skelex}(ii) supplies $\{E_m\}$ with
$\Lambda'\le1$ and $M\le8$, giving $N\le 2d\cdot8=48$ and $\Lambda=2=d-1$, which is
optimal by Corollary~\ref{u1:cor:ball-lower}.
\end{enumerate}
\end{theorem}
\begin{proof}
(i) If the maximum of $|x_1|,\dots,|x_d|$ is attained by a unique index $e$, then
$x\in V_e^{\operatorname{sign}x_e}$ and in no other cell; the set where the maximum
is attained twice is contained in the finite union of the sets $\{|x_i|=|x_j|\}$, $i<j$, of measure
zero, and its intersection with $\UAball^d$ is the null band.

(ii) Take $e=d$, $s=+$. For fixed $x'=(x_1,\dots,x_{d-1})$ with $|x'|<1$, the fibre
$\{x_d:\ x\in V_d^+\}$ is $\{x_d:\ \UAnorm{x'}_\infty<x_d,\ |x|<1\}=
(\UAnorm{x'}_\infty,\sqrt{1-|x'|^2})$, non-empty iff
$\UAnorm{x'}_\infty<\sqrt{1-|x'|^2}$, \UAie $|x'|^2+\UAnorm{x'}_\infty^2<1$, \UAie $x'\in D$.
For $|x'|\ge1$ the fibre is empty and $x'\notin D$.
Thus $V_d^+=\{x'\in D,\ \beta<x_d<\tau\}$ with the stated $\tau,\beta$.

$D=\bigcap_{i=1}^{d-1}\{|x'|^2+x_i^2<1\}$ is an intersection of open ellipsoids,
hence open and convex, and it is bounded. On $D$, $\nabla\tau=-x'/\tau$ and
\[
\UAnorm{\nabla\tau}_1=\frac{\sum_{i<d}|x_i|}{\tau}
\le\frac{(d-1)\UAnorm{x'}_\infty}{\tau}<d-1,
\]
since $\UAnorm{x'}_\infty<\tau$ on $D$; the supremum $d-1$ is approached along the
diagonal $x_1=\dots=x_{d-1}\to(d)^{-1/2}$ (where $\UAnorm{x'}_\infty/\tau\to1$ and all
$|x_i|$ are equal), so by Lemma~\ref{u1:lem:linf} the $\ell^\infty$-Lipschitz constant
of $\tau$ on $D$ is exactly $d-1$. Extend $\tau$ to $\UAR^{d-1}$ by McShane
(Lemma~\ref{u1:lem:mcshane}), preserving $d-1$. The function $\beta=\UAnorm{\cdot}_\infty$
is $1$-Lipschitz ($\ell^\infty$) on all of $\UAR^{d-1}$; and $\beta<\tau$ on $D$ is the
defining inequality of $D$.

(iii) Apply Lemma~\ref{u1:lem:split} to each $V_e^s$ with $K=D$, $\Lambda=d-1$,
and the given base constant $\Lambda'$: each $V_e^s$ agrees up to a null set with a union of $M$
recursive $\max(d-1,\Lambda')$-cells; there are $2d$ groups. For $d=3$ the
base is planar and Lemma~\ref{u1:d2:lem:skelex}(ii) gives $M\le8$,
$\Lambda'\le1$ (its cells lie inside $D$), so $\Lambda=\max(2,1)=2$ and
$N\le48$.
\end{proof}

\begin{remark}[Why the base is convex here]\label{u1:rem:whyconvex}
For the ball, the inequalities $|x_i|<\tau(x')=\sqrt{1-|x'|^2}$ that
define the base region $D$ give $|\partial_i\tau|<1$, and hence
$\UAnorm{\nabla\tau}_1<d-1$. Each of them is the \emph{convex} constraint
$2x_i^2+\sum_{j\ne i}x_j^2<1$, so $D$ is convex. It belongs to the
quadratic family $K^{(q)}_m$, for which Theorem~\ref{u1:thm:iterated-k}
gives a recursive decomposition. For a general concave profile the derivative
bounds can fail on the corresponding base, and the lower-dimensional bases need
not belong to a family closed under the same recursion
(Remark~\ref{u1:rem:notclaimed}). We carry out the
dominant-coordinate recursion of Section~\ref{u1:sec:gap} only for
this family.
\end{remark}

\subsection{Ellipsoids and diagonal images}\label{u1:sec:symmetric}

\begin{lemma}[Diagonal images]\label{u1:lem:diag}
Let $T(x)=\operatorname{diag}(a_1,\ldots,a_d)x+t$, with $a_i>0$.
A recursive $\Lambda$-skeleton maps to a recursive skeleton with the same
cell count and constant at most $\Lambda\max_{i,j}a_i/a_j$.
For a $C^1$ wall over a convex base, its exact constant on the scaled
base is $\sup\sum_{i\ne e}(a_e/a_i)|\partial_i\tau|$.
\end{lemma}
\begin{proof}
The coordinate graph structure is preserved, recursively. For a globally
$\Lambda$-Lipschitz wall, direct comparison of two points gives
$|a_e\tau(y/a^{(e)})-a_e\tau(z/a^{(e)})|
\le\Lambda a_e\max_{i\ne e}a_i^{-1}\|y-z\|_\infty$.
This requires no convexity. On a convex base the derivative formula
follows from Lemma~\ref{u1:lem:linf}; McShane extends that sharper bound
globally without changing the wall on its base. Translation does not
change a Lipschitz constant.
\end{proof}

\begin{proposition}[Axis-aligned ellipsoids]\label{u1:prop:ellipsoid}
Let $E=\operatorname{diag}(a)\UAball^d$ with $a_i>0$, and put
\[
L_e(a):=\sum_{i\ne e}\frac{a_e}{a_i}.
\]
For every $d\ge2$, $E$ has an unconditional recursive skeleton with
$N\le2^{d-1}d!$ (the diagonal image of the skeleton of
Theorem~\ref{u1:thm:iterated-k}; for $d=3$ also $N\le48$ with the planar base of
Theorem~\ref{u1:thm:ball}(iii)) and Lipschitz constant
\[
\Lambda_{\mathrm{constr}}(E)=\max_{1\le e\le d}L_e(a),
\]
the constant of its steepest top face (approached at the diagonal corner of the
base). Purely algebraically, $\max_eL_e(a)\ge d-1$ with equality
iff all $a_i$ are equal: taking $e$ with $a_e$ maximal makes every term
$a_e/a_i\ge1$. Combined with Corollary~\ref{u1:cor:ball-lower} this gives
$d-1\le\Lambda(E)\le\Lambda_{\mathrm{constr}}(E)$ for the body invariant
$\Lambda(E)$; we do \emph{not} claim the upper bound is sharp for $a$ non-constant.
\end{proposition}
\begin{proof}
Apply Lemma~\ref{u1:lem:diag} to the ball skeleton of Theorem~\ref{u1:thm:iterated-k}
(with $m=d$, $q=0$), or, for $d=3$, of Theorem~\ref{u1:thm:ball}(iii). The top
face of $T(V_e^+)$ is $y_e=a_e\sqrt{1-\sum_{i\ne e}(y_i/a_i)^2}$, whose constant
\emph{on the base} $T(D)$ (the image of $D$ under $x_i\mapsto a_ix_i$, $i\ne e$) is
$\sup_D\sum_{i\ne e}(a_e/a_i)|\partial_i\tau_{\mathrm{ball}}|$; since each
$|\partial_i\tau_{\mathrm{ball}}|<1$ on $D$ with the simultaneous equality approached
at the diagonal corner of $D$ (Theorem~\ref{u1:thm:ball}), this supremum is
$L_e(a)$.

\emph{Order of extension.} Definition~\ref{u1:def:rskel} requires the face to be
Lipschitz on all of $\UAR^{d-1}$, so we extend it by McShane's lemma. We do this
\emph{after} the diagonal scaling, applying the lemma to the restriction of the scaled face to
the convex set $T(D)$ (Lemma~\ref{u1:lem:mcshane}), which then extends with the same
constant $L_e(a)$. Directly scaling an arbitrary pre-existing extension guarantees only
the condition-number bound of Lemma~\ref{u1:lem:diag}. Extending after
scaling gives the constant stated here. The walls of the lower-level quadratic
sectors below are extended in the same way from their scaled convex bases.

\emph{The remaining faces.} The bottom face of the $e$-family is
$y_e=a_e\UAnorm{\,\cdot/a^{(e)}}_\infty$, of constant $a_e\max_{i\ne e}1/a_i\le L_e(a)$.
The faces of the base skeleton are, before scaling, the walls of the
sectors of $K^{(q)}_{m}$ with $q\ge1$ (Theorem~\ref{u1:thm:iterated-k}): a top
wall $\tau_q$ in a coordinate $e'$ has $|\partial_i\tau_q|=|y_i|/((q+1)\tau_q)<1/(q+1)\le\tfrac12$
on its base, so after scaling its constant is at most
$\tfrac12\sum_{i\ne e,e'}a_{e'}/a_i\le L_{e'}(a)$, and a bottom wall
$\UAnorm{\cdot}_\infty$ scales to constant at most $a_{e'}\max_{i\ne e'}1/a_i\le L_{e'}(a)$;
for the planar base of Theorem~\ref{u1:thm:ball}(iii) at $d=3$ the base faces
have constant $\le\max_{i,j}a_i/a_j\le\max_eL_e(a)$ by Lemma~\ref{u1:lem:diag}.
Hence no face exceeds $\max_eL_e(a)$, and the top faces attain it, so the
construction achieves $\Lambda_{\mathrm{constr}}(E)=\max_eL_e(a)$.
\end{proof}

\begin{remark}[General centrally symmetric bodies]\label{u1:rem:notclaimed}
This argument does not cover general centrally symmetric bodies. For the
quadratic profile, the bounds needed on the coordinate derivatives of
$\tau$ reduce to inequalities of the form $\tau\ge c_i|x_i|$, which define
a convex region. For a general smooth concave $\tau$ the region where the
same derivative bounds hold need not be convex, and the construction
stalls; the general convex-body problem is discussed in
Open questions~\ref{u1:gap:genconv}.
\end{remark}

\subsection{Dominant-coordinate recursion in every dimension}\label{u1:sec:gap}

\begin{proposition}[Reduction of the general-$d$ ball]\label{u1:prop:reduce}
For every $d\ge3$, a recursive skeleton of the bounded open convex set
$D^{(d)}=\{x'\in\UAR^{d-1}:\ |x'|^2+\UAnorm{x'}_\infty^2<1\}$ with data $(M,\Lambda')$
yields a recursive skeleton of $\UAball^d$ with $N\le2dM$ and $\Lambda=\max(d-1,
\Lambda')$. For $d=3$ this is unconditional ($D^{(3)}$ is planar).  For
$d\ge4$ the proposition by itself is a conditional reduction to the specific
set $D^{(d)}$ one dimension down; Theorem~\ref{u1:thm:iterated-k}
supplies that input.
\end{proposition}
\begin{proof}
This is Theorem~\ref{u1:thm:ball}(iii) read as a reduction: the only non-elementary
input is a recursive skeleton of $D^{(d)}\subset\UAR^{d-1}$.
\end{proof}

The reduction closes in every dimension: repeating this decomposition
preserves the family.

\begin{theorem}[Iterated dominant-coordinate construction]
\label{u1:thm:iterated-k}
For $q\ge0$, put
\[
 K_m^{(q)}=\{x\in\UAR^m:\ \UAnorm{x}_2^2+q\UAnorm{x}_\infty^2<1\}.
\]
Then $K_m^{(q)}$ has a recursive skeleton with
\[
 N_{m,q}=2^{m-1}m!,\qquad
 \Lambda_{1,q}=0,\qquad
\Lambda_{m,q}=\max\left\{1,\frac{m-1}{q+1}\right\}\quad(m\ge2).
\]
\end{theorem}
\begin{proof}
For $m=1$, the set $K_1^{(q)}$ is the interval
$(-1/\sqrt{1+q},1/\sqrt{1+q})$, so one cell of slope zero suffices.
Assume $m\ge2$.
For $e\in\{1,\ldots,m\}$ and $s\in\{-1,1\}$ retain the strict sector
\[
 W_{e,s}=\{x\in K_m^{(q)}:\ sx_e>\max_{i\ne e}|x_i|\}.
\]
The $2m$ sectors are disjoint and omit only tie hyperplanes.  With
$y=\pi_e x$ and $t=sx_e$, each sector is
\[
 \left\{(y,t):y\in K_{m-1}^{(q+1)},\quad
 \UAnorm{y}_\infty<t<\sqrt{\frac{1-\UAnorm{y}_2^2}{q+1}}\right\}.
\]
The lower wall is globally $1$-Lipschitz.  On the convex base the top wall
$\tau_q$ satisfies
\[
 \UAnorm{\nabla\tau_q(y)}_1
 =\frac{\UAnorm{y}_1}{(q+1)\tau_q(y)}
 <\frac{m-1}{q+1},
\]
with exact supremum $(m-1)/(q+1)$; extend it globally by McShane.  Split each
sector over every cell of the inductively obtained base skeleton.  Thus
\[
 N_{m,q}=2mN_{m-1,q+1},\qquad
 \Lambda_{m,q}=\max\left\{1,\frac{m-1}{q+1},
 \Lambda_{m-1,q+1}\right\},
\]
which gives the formulas.
\end{proof}

\begin{corollary}[Balls and axis-aligned ellipsoids]
\label{u1:cor:ball-all-d}
Every Euclidean ball satisfies
\[
 N_{\rm constr}(\mathbb B^d)=2^{d-1}d!,\qquad
 \Lambda(\mathbb B^d)=d-1.
\]
The cell count is not claimed minimal.  Every axis-aligned ellipsoid
$E=t+\operatorname{diag}(a_1,\ldots,a_d)\mathbb B^d$, $a_i>0$, has the same
construction count and satisfies
\[
 \Lambda(E)\le\Lambda_{\rm constr}(E)=\max_e a_e\sum_{i\ne e}a_i^{-1},
\]
where the first inequality is not claimed to be sharp
(Proposition~\ref{u1:prop:ellipsoid}; translation preserves Lipschitz constants).
\end{corollary}
\begin{proof}
Theorem~\ref{u1:thm:iterated-k} with $m=d$, $q=0$ gives the ball construction
with $N=2^{d-1}d!$ and $\Lambda=\max\{1,d-1\}=d-1$ for $d\ge2$ (and $\Lambda=0$
for $d=1$); Corollary~\ref{u1:cor:ball-lower} shows that no recursive skeleton
of $\UAball^d$ has a smaller constant.  The ellipsoid statement is
Proposition~\ref{u1:prop:ellipsoid} for $d\ge2$; for $d=1$ the ellipsoid is
an interval and both sides are zero.
\end{proof}

Figure~\ref{fig:coordinate-geometry} shows the planar cells and plots
the optimal slope.
\begin{manuscriptfigure}
\includegraphics[width=\textwidth]{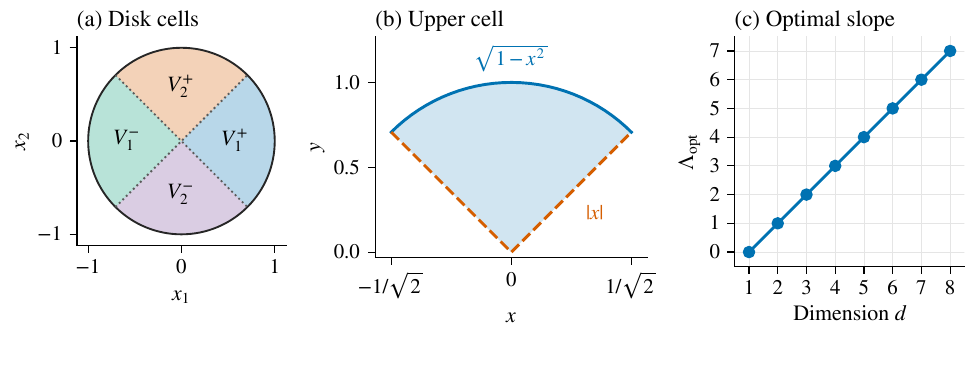}
\caption{Disk cells and optimal coordinate slopes.
Panel (a) partitions \(\mathbb B^2\) into
\(V_e^s=\{x\in\mathbb B^2:sx_e>\max_{i\ne e}|x_i|\}\), omitting only null tie lines.
Panel (b) shows
\(\{|x|<y<\sqrt{1-x^2},\ |x|<1/\sqrt2\}\).
Both walls are one-Lipschitz on the base, globally after McShane
extension. Slopes use the maximum norm on the base; for a \(C^1\)
wall on a convex base, the dual gradient norm is \(\ell^1\)
(Lemma~\ref{u1:lem:linf}).
Panel (c) plots the optimal slope \(\Lambda_{\rm opt}=d-1\) for the
standard simplex and ball, with \(d=1\) the interval base case
(Theorem~\ref{u1:thm:simplex} and
Corollaries~\ref{u1:cor:ball-lower}, \ref{u1:cor:ball-all-d}).
The construction for the ball uses at most \(2^{d-1}d!\) cells.
For general \(C^1\) convex bodies in \(\mathbb R^3\),
Theorem~\ref{u1:thm:c1-convex-three} gives every slope greater than
two; whether two is always attained remains open.}
\label{fig:coordinate-geometry}
\end{manuscriptfigure}

\begin{theorem}[Convex polytopes are single recursive cells]
\label{u1:thm:polytope-cell}
Let $P\subset\UAR^d$ be the interior of a bounded full-dimensional convex
polytope.  Then $P$ is a single recursive $\Lambda$-cell for some finite
$\Lambda$.  For a coordinate-elimination flag $\sigma$, one may take
\[
 \Lambda_{\rm FM}(P,\sigma)=
 \max_{2\le m\le d}\max_{j:a_{j,e_m}^{(m)}\ne0}
 \frac{\UAnorm{a_{j,\widehat e_m}^{(m)}}_1}{|a_{j,e_m}^{(m)}|},
\]
where $a_j^{(m)}\cdot z<b_j^{(m)}$ is an $H$-representation of the
successive projected polytope and $e_m$ is the eliminated coordinate.
For $d=1$, set $\Lambda_{\rm FM}(P,\sigma)=0$.
This is classical Fourier--Motzkin elimination
\cite{Ziegler} expressed as a cell description. The theorem
identifies polytopes as members of the class in
Definition~\ref{u1:def:rskel}.
\end{theorem}
\begin{proof}
At one level write
\[
 Q=\{(y,t):a_j\cdot y+c_jt<b_j,\ 1\le j\le F\}.
\]
Boundedness gives nonempty positive- and negative-$c_j$ families.  Define
\[
 \tau(y)=\min_{c_j>0}\frac{b_j-a_j\cdot y}{c_j},\qquad
 \beta(y)=\max_{c_j<0}\frac{b_j-a_j\cdot y}{c_j}.
\]
The Fourier--Motzkin projection of $Q$ off the coordinate $t$
\cite{Ziegler} (see \cite{Jing2020} for its complexity) is
\[
 Q_-=\{y:\ a_j\cdot y<b_j\ \text{for all $j$ with }c_j=0,\ \beta(y)<\tau(y)\},
\]
a bounded full-dimensional open polytope (the image of the bounded open
convex set $Q$ under a linear projection), and $Q$ is its interval sandwich
between the two walls: $Q=\{(y,t):\ y\in Q_-,\ \beta(y)<t<\tau(y)\}$.
Finite maxima and minima of affine functions are globally
$\ell^\infty$-Lipschitz with the displayed bound.  Induction along $\sigma$,
down to a bounded open interval in dimension one,
proves the theorem; the closed polytope differs only by its null boundary.
Redundant inequalities may be kept: they do not change $Q$ or $Q_-$ and
only enlarge the displayed bound.
\end{proof}

\begin{proposition}[Known definable-set consequence]
\label{u1:prop:pawlucki}
For every $d$, bounded open definable subsets of $\UAR^d$ have finite recursive
skeletons with a common constant depending only on $d$.
\end{proposition}
\begin{proof}[Source and translation]
Write $n=d$. Paw\l ucki's regular-cell decomposition and Lipschitz estimate
\cite{Pawlucki2008} give the following construction.
An open definable set decomposes into finitely many disjoint regular
$M$-cells after coordinate permutations, apart from a nowhere-dense
definable set, where $M=M_{3n}\ge1$ depends only on $n$.
Regularity is recursive, and the coordinate partial derivatives of
every wall are bounded by $M$. The regular-base estimate implies that
a wall on a $k$-dimensional regular base is globally Euclidean
Lipschitz with constant $k!M^k$.
Consequently its $\ell^\infty$ Lipschitz constant is at most
$\sqrt{k}\,k!M^k$, even when the base is not convex. Thus for $n\ge2$ one
may use the common constant
\[
 \Lambda_n=\max_{1\le k\le n-1}\sqrt{k}\,k!M^k.
\]
Boundedness excludes infinite walls. Extend each finite wall by McShane;
the values and strict inequalities on its base remain unchanged. The
exceptional definable set is nowhere dense and therefore has dimension
less than $n$ and is Lebesgue null. The resulting cells meet precisely
Definition~\ref{u1:def:rskel}. In dimension one finite unions of intervals
suffice.
\end{proof}

\begin{theorem}[Regular convex bodies in three dimensions]
\label{u1:thm:c1-convex-three}
Let $K\subset\mathbb R^3$ be a bounded full-dimensional convex body with
$C^1$ boundary. For every $\Lambda>2$, its interior has a finite recursive
$\Lambda$-skeleton. No definability assumption is required. More precisely,
there is a protected chart scale $h>0$ such that the construction gives
\[
 N\le7\bigl(\lceil\operatorname{diam}K/h\rceil+1\bigr)^3
\]
and all cells have extent at most $h$. The infimum of admissible skeleton
constants equals $2$; attainment of that infimum is not asserted.
\end{theorem}
\begin{proof}
We may take $K$ closed, since passing to the closure changes neither the
interior, nor the boundary, nor the diameter of $K$.
At $p\in\partial K$, choose a coordinate $e$ for which the absolute
$e$-component of the outward unit normal is largest. The boundary is
locally a $C^1$ graph $x_e=f(y)$ over the other two coordinates, and at
$p$ the sum of its two absolute partial derivatives is at most $2$.
Continuity gives a protected rectangular chart on which
$\|\nabla f\|_1<\Lambda$. Shrink its base to a rectangle and its core
so that every sufficiently small cube meeting the core lies in the chart
and its entire base is covered by $f$. By compactness finitely many cores
cover the boundary, and one $h>0$ works for every axis-parallel cube of
side $h$ meeting it. Convexity makes $f$ concave when the interior lies
below the graph, and convex when it lies above: the segment between any
two graph points stays in $K$, and in the rectangular chart this is
exactly the corresponding concavity or convexity inequality.

Partition space into open axis-parallel cubes of side $h$, omitting their
null boundaries. A cube whose interior misses $\partial K$ is either
entirely interior or entirely exterior; an interior cube is a recursive
$0$-cell. For a boundary cube, write $Q=B\times(a,a+h)$ after a coordinate
permutation, with $B$ its square base. If the interior side is below $f$,
then exactly
\[
 Q\cap\operatorname{int}K
 =\{(y,t):y\in U,\ a<t<\min(a+h,f(y))\},\qquad
 U=B\cap\{f>a\}.
\]
The set $U$ is open, bounded and convex, since $f$ is concave. If nonempty,
Lemma~\ref{u1:d2:lem:skelex}(ii), with its proved count $7$, partitions $U$
modulo a planar null set into at most seven recursive $1$-cells lying
inside $U$. Lift each base cell between the two displayed walls. The
nonconstant wall is $\Lambda$-Lipschitz on the convex square $B$;
truncation by a constant preserves this bound and McShane extension makes
it global. Every lift is a recursive $\Lambda$-cell, and the lifted
remainder is null by Fubini, since the fibers have length at most $h$.
If the interior is above $f$, use instead
$U=B\cap\{f<a+h\}$, the convex function $f$, and walls
$\max(a,f(y))$ and $a+h$; the same argument applies.

All cells lie inside their original cubes and are pairwise disjoint.
The grid has at most $(\lceil\operatorname{diam}K/h\rceil+1)^3$ relevant
cubes, because each coordinate range of $K$ has length at most its
diameter. This proves the count and extent claims. Finally, the support
functional in direction $(1,1,1)$ attains a maximum on $K$; at a
maximizer, $C^1$ regularity gives the diagonal normal. Thus
Corollary~\ref{u1:cor:ball-lower} forces every skeleton constant to be at
least $2$, while the construction works for every larger constant.
\end{proof}

\begin{lemma}[Coordinate support envelopes]\label{u1:lem:support-envelopes}
Let $K\subset\mathbb R^d$ be a compact convex body with support function
$h_K$. For $a\in[-1,1]^{d-1}$ let $q_e^\pm(a)$ have $e$-component $\pm1$
and other components $a$, and set
\[
 U_e(y)=\inf_a\{h_K(q_e^+(a))-a\cdot y\},\qquad
 L_e(y)=\sup_a\{a\cdot y-h_K(q_e^-(a))\}.
\]
Both functions are finite and globally $(d-1)$-Lipschitz in
$\ell^\infty$; $U_e$ is concave and $L_e$ is convex. Moreover
\[
 K=\bigcap_{e=1}^d\{x:L_e(\pi_ex)\le x_e\le U_e(\pi_ex)\},
\]
and the $2d$ graphs cover $\partial K$.
\end{lemma}
\begin{proof}
The indexing cube is compact, and every affine function in either
envelope has slope-vector $\ell^1$ norm at most $d-1$. Thus the envelopes
are finite and have the stated global bounds and convexity properties.
Every nonzero supporting normal has a largest absolute coordinate;
divide by its absolute value and assign it to the corresponding sign
and coordinate. This lists all supporting half-spaces, proving the
intersection identity. At a boundary point choose a supporting normal;
its assigned inequality is an equality there, so the corresponding
envelope also equals that coordinate at the point.
\end{proof}
These envelopes control the slope of the boundary but do not give
recursive base cells. Their active regions need not be convex, and the
lemma gives no finite recursive decomposition of them. Whether every
convex body has a finite recursive skeleton by some other construction is
a separate question.

\begin{gapx}[Remaining convex-body questions]\label{u1:gap:genconv}
Beyond the planar case and the $C^1$ three-dimensional case of
Theorem~\ref{u1:thm:c1-convex-three}, it remains open whether every
arbitrary nondefinable convex body has a finite recursive skeleton, whether every convex polytope or convex body admits one
with $\Lambda\le d-1$, and what quantitative cell/interface bounds are
available at a prescribed slope.  The one-cell polytope theorem does not give
a dimension-only slope: its constant $\Lambda_{\rm FM}(P,\sigma)$ contains, for
every facet of the polytope being projected whose unit normal has a nonzero
component $a_e$ in the eliminated coordinate and remaining components $a'$, the
ratio $\UAnorm{a'}_1/|a_e|$, which is unbounded as $a_e\to0$, and
Theorem~\ref{u1:thm:lower} only forces the quantity
$\UAnorm n_1/\UAnorm n_\infty-1\le d-1$.  The definable-set theorem does not give
sharp constants or quantitative cell counts.

The corresponding assertion for every Lipschitz function is false.  Let $d\ge2$ and
let $N\ge1$ be an integer.  On
\[
 B=(0,2\pi)\times(0,1)^{d-2},\qquad \tau_N(x')=N^{-1}\sin(Nx_1),
\]
the function $\tau_N$ is $1$-Lipschitz in $\ell^\infty$, whereas
$\{\tau_N>0\}\cap B$ has $N$ connected components.  Recursive cells are
connected, so no bound depending only on $d$ can control the number of cells
of a recursive skeleton of $\{x:\ x'\in B,\ 0<x_d<\tau_N(x')\}$.  A reduction
of the convex-body problem to the superlevel and sublevel regions of
slope-bounded boundary profiles, with a cell count depending only on $d$, must
therefore use concavity, convexity, or another explicit structural hypothesis.
\end{gapx}

\subsection{Geometric data for the face estimate}\label{u1:sec:skel-insert}

We now check that the face-assignment lemma applies to the cells
constructed for the simplex, the ball, ellipsoids and polytopes, all of
the form \eqref{u1:eq:cell} for $d\ge2$ and intervals for $d=1$.

\begin{proposition}[Compatibility with face assignment]
\label{u1:prop:interface}
The final cells, after base splitting where needed, of Theorems~\ref{u1:thm:simplex}, \ref{u1:thm:ball},
\ref{u1:thm:iterated-k}, and~\ref{u1:thm:polytope-cell}, and of
Proposition~\ref{u1:prop:ellipsoid}, are recursive $\Lambda$-cells in the sense of
Definition~\ref{u1:def:rskel}: for $d=1$ each is a bounded open interval with two endpoint faces, whose output pieces are the two complementary half-lines, and for $d\ge2$ each has a coordinate $e$, a recursive base cell
$\UACell_-$, and $\ell^\infty$-$\Lambda$-Lipschitz $\tau,\beta$ (defined on all of
$\UAR^{d-1}$ by Lemma~\ref{u1:lem:mcshane}) with $\beta<\tau$ on $\UACell_-$. Hence
Lemma~\ref{u1:lem:assign} applies verbatim: $\UAR^d\setminus\UACell$ is, up to a null
set, the disjoint union of $\le2d$ face pieces, each on the output side of a
$\Lambda$-Lipschitz graph, and each cell sits in the prism of each face with depth
$\le$ extent $\le d_0$. The constructions use only
Definition~\ref{u1:def:rskel}, elementary max/min Lipschitz bounds, McShane
extension, and lower-dimensional recursive cells; they never invoke
Theorem~\ref{u1:thm:face}, Theorem~\ref{u1:thm:main} or the proof of
Lemma~\ref{u1:lem:assign}.
\end{proposition}

\section{The estimate for one graph face}\label{u1:sec:prelim}
By the face assignment of Lemma~\ref{u1:lem:assign} it is enough to
estimate one graph face at a time. The difficulty on a face is that the graph oscillates. In the
collar next to the graph we use mass bounds alone. On the remaining
dyadic shells we use a tangential partition adapted to the normal depth:
nearby outputs are separated from the input in the normal direction, and
the remaining outputs in a tangential coordinate. In either case the
interval gap estimate bounds
the separated factor at a cost that does not depend on scale, and the
other coordinates enter through mass bounds. Section~\ref{sec:boxes}
then sums the face estimates over the chosen skeleton.

For a face with normal coordinate $x_1$, write $x'=(x_2,\ldots,x_d)$.
The walls are $\Lambda$-Lipschitz in the maximum norm, with
$\Lambda\ge0$; $h/(12\Lambda)=+\infty$ when $\Lambda=0$.
Permuting the normal coordinate also permutes the frequency-box sides.
At the spectral counting step set $p=1/D$. For a fixed pair $A_0,B_0$,
write $A=cA_0$ and $\Lambda_\varepsilon(c)=\Lambda_\varepsilon(cA_0,B_0)$.

\subsection{One-dimensional interval estimates}\label{u1:d2:sec:prelim}

The one-dimensional band projection has kernel
$g_b(w)=\sin(\pi bw)/(\pi w)$. For a centered axis box
$B^\circ=\prod_{i=1}^d(-b_i/2,b_i/2)$ its projection is the tensor
product of these interval projections. We use
\begin{equation}\label{u1:d2:eq:G}
G_p(\ell,b)\;=\;\pi e\,b+12.5+4.5\log_{2,+}(\ell p),
\end{equation}
the one-sided tail budget of \cite{Afard1d}, and
$N_q(\ell,b):=\sum_n\lambda_n\bigl(P_IQ_{(-b/2,b/2)}P_I\bigr)^q$ for an
interval $I$ of length $\ell$ (independent of the position of $I$).

\begin{lemma}[Tensor multiplicativity; {\cite[Lemma~2.4]{AfardI}}]
\label{u1:d2:lem:tensor}
$\UAnorm{X\otimes Y}_p^p=\UAnorm X_p^p\,\UAnorm Y_p^p$.
\end{lemma}
\begin{proof}
The tensor products of left and right singular vectors give the nonzero
singular values $s_j(X)s_k(Y)$, with multiplicities. Tonelli's theorem
then proves the equality, including the case of an infinite sum.
\end{proof}

\begin{lemma}[Finite-rank interval estimate]\label{u1:d2:lem:bl}
Let $I$ be an interval of length $\ell>0$, let $b>0$, and let $0<p\le1$.
For every integer $N\ge\pi e b\ell$,
\[
 s_{N+1}(Q_{(-b/2,b/2)}P_I)\le\sqrt{b\ell}\,2^{-N},
 \qquad
 \|Q_{(-b/2,b/2)}P_I\|_p^p\le\pi e b\ell+1+\frac3p.
\]
In particular the weaker bound with $6/p$ also holds.
\end{lemma}
\begin{proof}
The one-dimensional Taylor calculation in Lemma~\ref{u3:lem:rectangle}
gives the stated singular-value bound and, before its final relaxation
to $4/p$, the bound $\pi eb\ell+1+3/p$.
\end{proof}

\begin{lemma}[Tangential mass]\label{u1:d2:lem:mass}
For $q=p/2$, $0<p\le1$, and $N_q(\ell,b)$ as above,
\[
 N_q(\ell,b)\le2\ell b+\frac{2\sqrt2}{p}G_p(\ell,b).
\]
Also $N_q(\ell,b)=\|Q_{(-b/2,b/2)}P_I\|_p^p$, so
\[
 N_q(\ell,b)\le\pi e b\ell+1+\frac3p
 \le9b\ell+\frac7p.
\]
The quantity $N_q$ is nondecreasing in $\ell$.
\end{lemma}
\begin{proof}
For $S=P_IQ_{(-b/2,b/2)}P_I$, write its eigenvalues as $\lambda_n$.
The restricted Fourier transform gives $\operatorname{Tr}S=\ell b$.
For $\lambda\ge1/2$, $\lambda^q\le2\lambda$; for
$\lambda<1/2$, $\lambda^q\le\sqrt2[\lambda(1-\lambda)]^q$.
Since $T^*T=S-S^2$ for $T=P_{I^c}QP_I$, summation and
Lemma~\ref{u1:lem:one-sided-gap-mass} prove the first bound.
The remaining bounds follow from Lemma~\ref{u1:d2:lem:bl} and
$\pi e<9$, $1+3/p\le7/p$. Translation and input enlargement prove
monotonicity. The argument also applies to partial sums if finiteness
has not yet been established; the displayed bounds then prove it.
\end{proof}

\begin{lemma}[Spectral monotonicity in the window]\label{u1:wm:lem:mono}
If $I'\subset I$ are bounded intervals and $B^\circ=(-b/2,b/2)$ with $b>0$, then
$\lambda_n(S_{I',B^\circ})\le\lambda_n(S_{I,B^\circ})$ for every $n$.
Consequently $\ell\mapsto N_q(\ell,b)$ is nondecreasing.
\end{lemma}

\begin{proof}
$\lambda_n(S_{I'})=s_n(Q_{B^\circ}P_{I'})^2
=s_n(Q_{B^\circ}P_IP_{I'})^2\le s_n(Q_{B^\circ}P_I)^2
=\lambda_n(S_I)$, using $P_{I'}=P_IP_{I'}$ and
$s_n(XP_{I'})\le s_n(X)$. The monotonicity of $N_q$ follows
termwise.
\end{proof}

\begin{lemma}[Output enlargement]\label{u1:wm:lem:enlarge}
Let $A_\nu\subset A\subset\UAR^d$ be measurable and let $X$ be bounded, with
$P_{A_\nu^c}XP_{A_\nu}$ compact (so that its singular values are the
eigenvalues of its modulus; for a merely bounded operator read $s_n$ as the
$n$-th approximation number, for which the same inequality holds). Then
$s_n(P_{A^c}XP_{A_\nu})\le s_n(P_{A_\nu^c}XP_{A_\nu})$
for all $n$.
\end{lemma}

\begin{proof}
$A^c\subset A_\nu^c$, so $P_{A^c}=P_{A^c}P_{A_\nu^c}$ and
$s_n(P_{A^c}XP_{A_\nu})=s_n\bigl(P_{A^c}\,(P_{A_\nu^c}XP_{A_\nu})\bigr)
\le s_n(P_{A_\nu^c}XP_{A_\nu})$.
\end{proof}

\begin{lemma}[Set enlargement; {Lemmas~\ref{u1:wm:lem:mono}--\ref{u1:wm:lem:enlarge}}]
\label{u1:d2:lem:enlarge}
If $E\subset E'$ and $O\subset O'$ then for every $n$,
\[
s_n\bigl(P_{O}\,X\,P_{E}\bigr)\;\le\;s_n\bigl(P_{O'}\,X\,P_{E'}\bigr)
\]
whenever the right side is compact.
\end{lemma}
\begin{proof}
The result follows from $P_OXP_E=P_O\,(P_{O'}XP_{E'})\,P_E$ and Lemma~\ref{u1:d2:lem:svcalc}.
\end{proof}

\begin{lemma}[Frequency centering; argument of {\cite[Proposition~3.1]{AfardI}}]
\label{u1:d2:lem:center}
Let $d\ge1$ and let $B=\bigsqcup_{k=1}^{M}B_k\subset\mathbb R^d$
be a finite disjoint union of boxes with side lengths
$b_1^{(k)},\ldots,b_d^{(k)}$ and centers $\xi_k$. For $0<p\le1$
and measurable $E,O$ with $|E|<\infty$,
\[
\UAnorm{P_O\,Q_B\,P_E}_p^p\;\le\;
\sum_{k=1}^{M}\UAnorm{P_O\,Q_{B^\circ_k}\,P_E}_p^p ,
\]
where $B_k^\circ=B_k-\xi_k$ is the centered box.
\end{lemma}
\begin{proof}
$Q_B=\sum_kQ_{B_k}$ and Rotfel'd give the sum. The modulation
$M_{\xi_k}f(x)=e^{2\pi i\xi_k\cdot x}f(x)$ is unitary, commutes with every
spatial projection, and satisfies
\[
 M_{\xi_k}^{*}Q_{B_k}M_{\xi_k}=Q_{B_k-\xi_k}=Q_{B_k^\circ}.
\]
Thus each summand has the same Schatten mass after centering.
\end{proof}

Conventions: $\log_{2,+}t=\max(0,\log_2 t)\ (t>0),\quad\log_{2,+}0=0$, $\ln_+t=\max(0,\ln t)$;
$D=1/p$ in general estimates, with $D=\UALt$ at the spectral choice; $\Lambda\ge0$ and
expressions $h/(12\Lambda)$ are read as $+\infty$ when $\Lambda=0$.

\subsection{The gap lemma}\label{u1:d2:sec:gap}

\begin{lemma}[Gap lemma]\label{u1:d2:lem:gap}\label{u1:lem:gap}
Let $I\subset\UAR$ be an interval of length $\ell\in(0,\infty)$, let $O\subset\UAR$ be
measurable with $\UAdist(O,I)\ge\theta\ell$ for some $\theta>0$, and let
$b>0$. Set
\[
\rho_\theta=1+2\theta+2\sqrt{\theta(1+\theta)},\qquad
\kappa_\theta^2=\frac{32}
{\pi^2\,(1-\rho_\theta^{-1})^2(1-\rho_\theta^{-2})\,\rho_\theta}.
\]
Then with $C:=P_O\bigl[\tfrac1{\pi(u-v)}\bigr]P_I$ (Cauchy sandwich) one has
$s_{N+1}(C)\le\kappa_\theta\,\rho_\theta^{-N}$ for all $N\ge0$, and for all
$0<p\le1$,
\[
\UAnorm{P_O\,Q_{(-b/2,b/2)}\,P_I}_p^p\;\le\;\frac{C_\theta}{p},
\qquad
C_\theta:=\frac{2\max(1,\kappa_\theta\rho_\theta)}{\ln\rho_\theta}.
\]
The bound is independent of $b$ and of $\ell$. Numerically
$\rho_{1/3}=3$, $\rho_{9/13}\approx4.55$, $\rho_1=3+2\sqrt2$, and the
mass bound holds with the constant $10$ for every $\theta\ge\tfrac13$
(the hypothesis at $\theta$ implies the one at $\tfrac13$, where
$C_{1/3}\le9.04$; the function $\theta\mapsto C_\theta$ itself is not
monotone and exceeds $10$ for $\theta\gtrsim55$).
\end{lemma}

\begin{proof}
\emph{Step 1 (stripping).} Writing
$\sin(\pi b(u-v))=\sum_{\sigma=\pm1}\frac{\sigma}{2i}
e^{i\pi\sigma bu}e^{-i\pi\sigma bv}$, the band kernel factors as
\[
P_O\,Q_{(-b/2,b/2)}\,P_I=\sum_{\sigma=\pm1}\frac{\sigma}{2i}\,
M_\sigma\,C\,M_\sigma^{\,\prime},
\]
with $M_\sigma,M_\sigma'$ unimodular multiplications. By
Lemmas~\ref{u3:lem:projection} and~\ref{u3:lem:subadditivity},
$\UAnorm{P_OQP_I}_p^p\le 2\cdot2^{-p}\UAnorm C_p^p\le2\UAnorm C_p^p$.

\emph{Step 2 (exact Chebyshev expansion).} Let $c_I$ be the center of $I$
and map $v=c_I+\tfrac\ell2 t$, $t\in[-1,1]$, $x=x(u)=\tfrac2\ell(u-c_I)$,
so $|x|\ge1+2\theta$ on $O$ and the kernel of $C$ is
$\tfrac{2}{\pi\ell}\cdot\tfrac1{x-t}$. For $x>1$ the classical generating
identity gives, with $z=z(x)=x+\sqrt{x^2-1}$,
\begin{equation}\label{u1:d2:eq:cheb}
\frac1{x-t}=\frac{2}{\sqrt{x^2-1}}\;{\sum_{m\ge0}}'\;z^{-m}\,T_m(t),
\end{equation}
where the prime halves the $m=0$ term; indeed with $t=\cos\varphi$ the
right side is
$\tfrac{2}{\sqrt{x^2-1}}\,\mathrm{Re}\bigl[\tfrac12+
\tfrac{e^{i\varphi}/z}{1-e^{i\varphi}/z}\bigr]
=\tfrac{2}{\sqrt{x^2-1}}\cdot\tfrac{z^2-1}{2(z^2-2zt+1)}
=\tfrac1{x-t}$, using $z^2-2zt+1=2z(x-t)$ and
$\sqrt{x^2-1}=\tfrac{z^2-1}{2z}$. For $x<-1$ apply \eqref{u1:d2:eq:cheb} at
$(-x,-t)$ and use $T_m(-t)=(-1)^mT_m(t)$; the coefficient moduli are
unchanged. Note $z(|x|)\ge\rho_\theta$ on $O$, since
$z(1+2\theta)=\rho_\theta$ and $z$ is increasing.

\emph{Step 3 (Hilbert--Schmidt tail).} Let $F_N$ be the kernel obtained by
truncating \eqref{u1:d2:eq:cheb} to $m<N$; then $\UArank F_N\le N$ since each term
is a product of a function of $u$ and a function of $v$. On $O\times I$,
put $z=z(|x|)$. Using $|T_m|\le1$ and summing the geometric tail,
\[
\Bigl|\frac{2}{\pi\ell(x-t)}-F_N\Bigr|
\le\frac{2}{\pi\ell}\cdot\frac{2}{\sqrt{x^2-1}}\cdot
\frac{z^{-N}}{1-z^{-1}} .
\]
Squaring, integrating $dv=\tfrac\ell2dt$ over $I$ (which gives the
factor $\ell$) and $du=\tfrac\ell2dx$ over $O$, and enlarging $O$ to
$\{|x|\ge1+2\theta\}$,
\[
\UAnorm{C-F_N}_{\mathrm{HS}}^2
\le\frac{8}{\pi^2(1-\rho_\theta^{-1})^2}
\cdot 2\!\!\int_{1+2\theta}^{\infty}\!\frac{z(x)^{-2N}}{x^2-1}\,dx .
\]
Substituting $x=\tfrac12(z+z^{-1})$, so $dx/(x^2-1)=2\,dz/(z^2-1)$, and
using $z^2-1\ge z^2(1-\rho_\theta^{-2})$,
\[
2\int_{1+2\theta}^{\infty}\frac{z^{-2N}}{x^2-1}dx
=4\int_{\rho_\theta}^{\infty}\frac{z^{-2N}}{z^2-1}dz
\le\frac{4\,\rho_\theta^{-2N-1}}{(1-\rho_\theta^{-2})(2N+1)} .
\]
Hence $\UAnorm{C-F_N}_{\mathrm{HS}}\le\kappa_\theta\rho_\theta^{-N}$, and
$s_{N+1}(C)\le\kappa_\theta\rho_\theta^{-N}$ by
Lemma~\ref{u1:d2:lem:svcalc}. The envelope is dimensionless: $\ell$ and the
position of $I$ have cancelled, and $b$ never entered.

\emph{Step 4 (mass).} Summing,
$\UAnorm C_p^p\le\sum_{N\ge0}\kappa_\theta^p\rho_\theta^{-Np}
=\kappa_\theta^p/(1-\rho_\theta^{-p})$. Since
$1-e^{-x}\ge xe^{-x}$, $1/(1-\rho^{-p})\le\rho^{p}/(p\ln\rho)$, so for
$p\le1$, $\UAnorm C_p^p\le\max(1,\kappa_\theta\rho_\theta)/(p\ln\rho_\theta)$,
and Step~1 gives the claim. At $\theta=\tfrac13$,
$\rho=3$, $\kappa^2=27/\pi^2$, $\kappa\rho\approx4.96$,
$C_{1/3}\approx9.0$; at $\theta=\tfrac9{13}$, $C\approx6.7$; at $\theta=1$,
$C\approx6.0$. For any $\theta\ge\tfrac13$ the hypothesis implies the
$\theta=\tfrac13$ case, so the mass bound always holds with
$C_{1/3}\le9.04\le10$ (the formula $C_\theta$ itself has its minimum
near $\theta\approx2.5$ and, for $\theta\ge\tfrac13$, exceeds $10$ only for
$\theta\gtrsim55$).
\end{proof}

\begin{lemma}[One-sided gap and interval off-diagonal mass]
\label{u1:lem:one-sided-gap-mass}
Let $b>0$. A null interval gives the zero operator.
If $I$ is a bounded interval of positive length and the measurable
set $O$ is contained in one of the two half-lines
at distance at least $|I|$ from $I$, then
\[
 \|P_OQ_{(-b/2,b/2)}P_I\|_p^p\le\frac2p
 \qquad(0<p\le1).
\]
For an interval $I$ of length $\ell\in(0,\infty)$, either exterior half-line $O$
adjacent to an endpoint of $I$, and $0<p\le1$,
\[
 \|P_OQ_{(-b/2,b/2)}P_I\|_p^p
 \le\frac1p\bigl(\pi e b+6+2\log_{2,+}(\ell p)\bigr)
 \le\frac1pG_p(\ell,b).
\]
Thus $\|P_{I^c}Q_{(-b/2,b/2)}P_I\|_p^p\le2G_p(\ell,b)/p$.
\end{lemma}
\begin{proof}
For the first assertion, keep just one half-line in the
Hilbert--Schmidt integral in the proof of Lemma~\ref{u1:d2:lem:gap}.
With $\rho=3+2\sqrt2>5$, its Cauchy approximants have errors at most
$\kappa\rho^{-N}$, where
\[
 \kappa^2=\frac{16}
 {\pi^2(1-\rho^{-1})^2(1-\rho^{-2})\rho}.
\]
Stripping the two phases therefore gives
\[
 \|P_OQP_I\|_p^p
 \le\frac{2^{1-p}\kappa^p}{1-\rho^{-p}}
 \le\frac2{p\log\rho}\left(\frac{\kappa\sqrt\rho}{2}\right)^p
 \le\frac2p.
\]
Here $1-e^{-x}\ge xe^{-x/2}$, and
$\kappa^2\rho/4=4/[\pi^2(1-\rho^{-1})^2(1-\rho^{-2})]<1$;
the latter follows already from $\rho>5$, $\pi^2>9$, since
$9(4/5)^2(24/25)>4$. Also $\log\rho>1$.

For the adjacent half-line, let $D=1/p$. Up to null sets, partition the
input into its endpoint collar of length $\min(\ell,D)$ and the pieces of
positive length whose distances from that endpoint lie in $[2^jD,2^{j+1}D)$, $j\ge0$.
The collar costs at most $D(\pi e b+4)$ by
Lemma~\ref{u1:d2:lem:bl}, after dropping the output projection. Each
remaining interval has length at most $2^jD$ and distance at least
$2^jD$ from the half-line, so its cost is at most $2D$.
There are at most $1+\log_{2,+}(\ell/D)$ such pieces.
Subadditivity proves the second bound. Finally partition $I^c$ into
its two adjacent half-lines. All decompositions here are finite.
\end{proof}

\begin{corollary}[Logarithmic form]\label{u1:d2:cor:gaplog}\label{u1:lem:gaplog}
Let $I$, $O$, $b$ and $\ell$ be as in Lemma~\ref{u1:d2:lem:gap}, but assume only
$\UAdist(O,I)\ge\gamma>0$, and let $0<p\le1$. Then
\[
\UAnorm{P_O\,Q_{(-b/2,b/2)}\,P_I}_p^p\;\le\;
\frac{40}{p}\Bigl(1+\log_{2,+}\frac{\ell}{\gamma}\Bigr).
\]
\end{corollary}
\begin{proof}
Split $O=O_-\sqcup O_+$ into the parts left and right of $I$ and treat
$O_+$; $O_-$ is symmetric. Let $r_0=\sup I$ and partition
$I=\bigsqcup_{k\ge0}I_k$ with $I_0=I\cap(r_0-\gamma,r_0]$ and
$I_k=I\cap(r_0-2^k\gamma,\,r_0-2^{k-1}\gamma]$ for $k\ge1$; at most
$2+\log_{2,+}(\ell/\gamma)$ pieces have positive length; discard the others. For $k\ge1$,
$|I_k|\le2^{k-1}\gamma$ and
$\UAdist(O_+,I_k)\ge\gamma+2^{k-1}\gamma\ge|I_k|$ (and
$\UAdist(O_+,I_0)\ge\gamma\ge|I_0|$), so Lemma~\ref{u1:d2:lem:gap} applies to each
pair with $\theta\ge1$, giving mass $\le10/p$. Rotfel'd over $k$ and over
the two sides yields the claim (with constant
$2\cdot10\cdot2=40$ absorbing the bookkeeping).
\end{proof}

\begin{remark}[Finite-rank meaning]\label{u1:d2:rem:gapnum}
Each Chebyshev term used above is a product of square-integrable
functions of the input and of the output, since the output coefficient
decays at least as $|x|^{-1}$ and the input interval is bounded. The
partial sums are therefore bounded finite-rank operators, and the
singular values are controlled by the integrated remainder rather than by
a formal expansion of the kernel.
\end{remark}

\subsection{\texorpdfstring{The face theorem in dimension $d$}{The face theorem in dimension d}}\label{u1:sec:face}

Let $G:\UAR^{d-1}\to\UAR$ be $\Lambda$-Lipschitz, let
$W=\prod_{i=2}^dW_i\subset\UAR^{d-1}$ be a box with side lengths
$L_i=|W_i|$, let $\delta\ge0$, and set
\[
\Pi:=\{y:\ y'\in W,\ G(y')-\delta\le y_1\le G(y')\}.
\]

\begin{theorem}[Face theorem]\label{u1:thm:face}
With this notation, let $d\ge1$, $\Lambda\ge0$, $0<p\le1$,
$D=1/p$, and
\[
 R_\delta=1+\log_{2,+}(\delta/D),\qquad
 \mathcal L_i=\max(L_i,\delta)\quad(2\le i\le d).
\]
For measurable $A'\subset\Pi$ and
$O\subset\{x:x_1\ge G(x')\}$,
\begin{equation}\label{u1:eq:face-strong}
 \|P_OQ_{B^\circ}P_{A'}\|_p^p
 \le200^d(1+\Lambda)^{d-1}\prod_{i=1}^d(1+b_i)
 D R_\delta\prod_{i=2}^d(\mathcal L_i+D).
\end{equation}
Empty products are one. In dimension one, $G$ is a constant and $\Pi$
is an interval. A zero spatial or frequency side, or $\delta=0$, gives
the zero operator. At $p=1/\UALt$, the expanded face envelope holds with
the explicit absolute constant $C=200$:
\[
 \|P_OQ_{B^\circ}P_{A'}\|_p^p\le
 200^d(1+\Lambda)^{d-1}\prod_i(1+b_i)
 \UALt(1+\UAgm)\prod_{i=2}^d\bigl(\mathcal L_i+\UALt(1+\UAgm)\bigr),
\]
where $\UAgm=1+\log_{2,+}(\mathcal L^*p)$ and
$\mathcal L^*=\max(\{\delta\}\cup\{L_i:2\le i\le d\})$.
\end{theorem}
\begin{proof}
We may enlarge the input to $\Pi$. Assume first $d\ge2$ and all
spatial and frequency side lengths and $\delta$ are positive.
Write $r(y)=G(y')-y_1$. Discard the null graph $r=\delta$ and partition the
remaining input into the collar $r<D$
and the shells $h_j\le r<2h_j$ of positive measure, where $h_j=2^jD$, $j\ge0$.
Only indices with $h_j<\delta$ occur. Their number $J$ and scales satisfy
\begin{equation}\label{u1:eq:face-shell-sums}
 J\le R_\delta,\qquad \sum_jh_j<2\delta,\qquad
 \sum_jD/h_j<2.
\end{equation}
This covers the input up to a null set at every depth; no separate estimate at a deep threshold is needed.

At scale $h$, cut each $W_i$ into intervals of length at most
$w_i=\min(L_i,h/(12\Lambda))$. If $\Lambda=0$, use just the
single interval $W_i$. The number of intervals satisfies
$n_i(h)\le1+12\Lambda L_i/h$. For the collar take $h=D$.
By the second mass bound of Lemma~\ref{u1:d2:lem:mass},
\begin{align}
 H_i(h)&:=\sum_{V_i}N_{p/2}(|V_i|,b_i)
 \le9b_iL_i+7D+84\Lambda DL_i/h,\label{u1:eq:face-H}\\
 H_i(h)&\le100(1+\Lambda)(1+b_i)(L_i+D)
 \qquad(h\ge D).\label{u1:eq:face-H-uniform}
\end{align}
The last, possibly shorter, interval obeys exactly the same estimates.

For a product window $V=\prod_{i\ge2}V_i$, its collar input lies in
$[\inf_VG-D,\sup_VG]\times V$, whose normal interval has length at most
$13D/12$. Drop the output projection and tensorize. Summing over windows
gives a collar contribution at most
\begin{equation}\label{u1:eq:face-collar-new}
 17(1+b_1)D\prod_{i=2}^dH_i(D).
\end{equation}
Here and below the factor $17$ bounds $10b_1+7$ by $17(1+b_1)$.

For a shell at scale $h$, its input over $V$ lies in
$I_V\times V$, with
$I_V=[\inf_VG-2h,\sup_VG-h]$ of length at most $13h/12$.
Let $V_i'=\{x_i:\operatorname{dist}(x_i,V_i)<w_i\}$ and
$V'=\prod_iV_i'$. When $\Lambda>0$ each side of $V'$ has length at
most $3h/(12\Lambda)$, so the oscillation of $G$ on $V'$ is at most
$h/4$. The same conclusion holds for constant $G$ when $\Lambda=0$.
For $x'\in V'$, the normal output begins at least $3h/4$ above
$\sup I_V$. The gap lemma with $\theta\ge9/13$ gives a normal mass
at most $10D$. Thus all near shell contributions total at most
\begin{equation}\label{u1:eq:face-near-new}
 10D J\prod_{i=2}^d100(1+\Lambda)(1+b_i)(L_i+D).
\end{equation}

Partition the remaining output by its first coordinate $i\ge2$ outside
$V_i'$. This is an exact disjoint partition; enlarge the other output
coordinates to $\mathbb R$. In coordinate $i$, the input interval is
at distance at least $w_i\ge|V_i|$ from $(V_i')^c$, so its gap mass is
at most $10D$. The normal input has mass at most $10b_1h+7D$.
After summing the window indices, the contribution for this separating
coordinate is therefore at most
\[
 10D\sum_j n_i(h_j)(10b_1h_j+7D)
                  \prod_{k\ne i,\ k\ge2}H_k(h_j).
\]
All products here are tensor-product operators after set
enlargement. The count in the separating coordinate remains present.
Using \eqref{u1:eq:face-shell-sums},
\begin{align*}
 \sum_j n_i(h_j)(10b_1h_j+7D)
 &\le20b_1\delta+7DR_\delta
       +120\Lambda b_1L_iR_\delta+168\Lambda L_i\\
 &\le320(1+\Lambda)(1+b_1)R_\delta(\mathcal L_i+D).
\end{align*}
Use \eqref{u1:eq:face-H-uniform} in every other tangential coordinate,
replace $L_k$ by $\mathcal L_k$, and insert the harmless missing factor
$1+b_i\ge1$. If $m=d-1$, the sum of the collar, near, and all $m$ far
contributions is bounded by
\[
 (27+32m)100^m(1+\Lambda)^m\prod_i(1+b_i)
 D R_\delta\prod_{i=2}^d(\mathcal L_i+D).
\]
Since $27+32m\le200\,2^m$, this is at most the right-hand side of
\eqref{u1:eq:face-strong}. The estimate for the far part accounts explicitly for both its
normal mass and every tangential window; no additional
summation or overlap bound is needed.

For $d=1$, drop the output on the collar, costing at most
$17(1+b_1)D$, and apply the gap lemma to each remaining shell, costing
at most $10D J$. Their sum is at most
$27(1+b_1)DR_\delta\le200(1+b_1)DR_\delta$.
Null sides give zero spatial or frequency projection by Fubini's theorem.
Finally $R_\delta\le\UAgm\le1+\UAgm$ and $D\le D(1+\UAgm)$ give the
last display. Reflections and coordinate permutations are unitary and
preserve this argument with the corresponding box sides permuted.
\end{proof}

Figure~\ref{fig:graph-face-mechanism} shows the collar, the shells and
the separated outputs used in this proof.
\begin{manuscriptfigure}
\centering
\includegraphics[width=\textwidth]{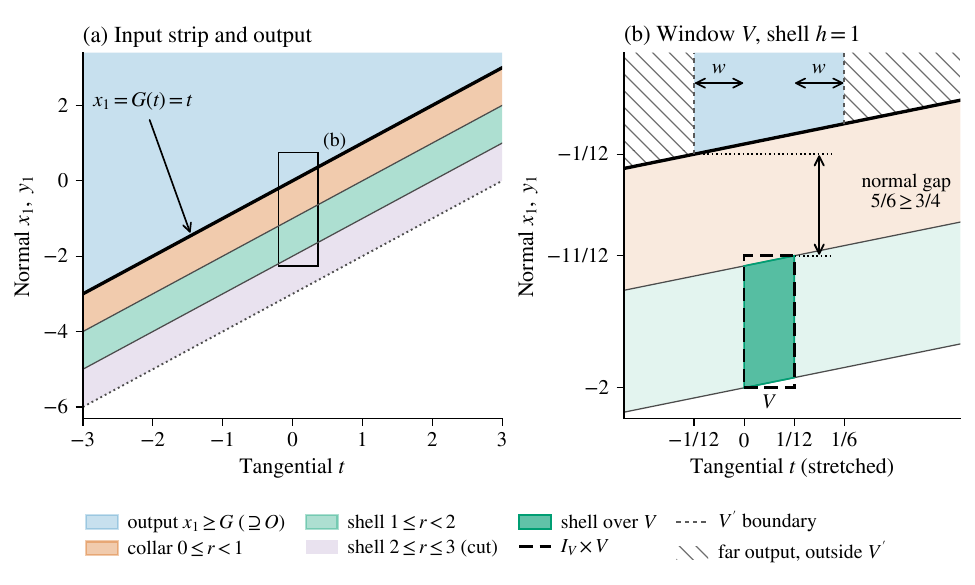}
\caption{Proof geometry of Theorem~\ref{u1:thm:face} for one exact
configuration: $G(t)=t$, $W=[-3,3]$, $\Lambda=1$,
$D=1/p=1$ and $\delta=3$. Here $p=1$ is the endpoint of the Schatten
estimate; the spectral counting choice is $D=\ln(1/[\varepsilon(1-\varepsilon)])>\ln4$.  (a)~The input strip $0\le r=G(t)-y_1\le\delta$ splits
into the collar $r<1$ and the shells $1\le r<2$ and $2\le r\le3$, the last
truncated at $\delta$; here $J=2\le R_\delta=1+\log_2 3$,
$\sum_jh_j=3<2\delta$ and $\sum_jD/h_j=3/2<2$, as in
\eqref{u1:eq:face-shell-sums}.  The output is drawn as the full epigraph
$x_1\ge G(t)$, an enlargement of an arbitrary admissible $O$.
(b)~Zoom with the tangential axis stretched, for the shell $h=1$ and the
window $V=[0,1/12]$ ($w=h/(12\Lambda)=1/12$).  The shell over $V$ (solid)
is a proper subset of its containing rectangle $I_V\times V$ (dashed),
$I_V=[-2,-11/12]$, $|I_V|=13/12$.  Near outputs $x'\in V'=(-1/12,1/6)$ lie
above $G$ with normal gap $\inf_{V'}G-\sup I_V=5/6\ge3/4$; far outputs,
outside $V'$, are tangentially separated from $V$ by at least $w$.  In
higher dimension the far output is partitioned by its first separating
tangential coordinate.}
\label{fig:graph-face-mechanism}
\end{manuscriptfigure}

\section{Summation over the skeleton}\label{sec:boxes}\label{u1:sec:main}
We now combine the plunge reduction of Lemma~\ref{u3:lem:projection},
frequency centering (Lemma~\ref{u1:d2:lem:center}), Schatten summation
(Lemma~\ref{u3:lem:subadditivity}), face assignment
(Lemma~\ref{u1:lem:assign}) and the face theorem. The dilation of a
skeleton preserves its slope and bounds all cell extents by the dilated
diameter (Remark~\ref{u1:d2:rem:scaling}), so every face estimate is
applied with tangential sides and normal depth at most $cd_0$.

\begin{theorem}[Explicit skeleton estimate]\label{u1:thm:main}
Let $A_0\subset\UAR^d$ admit a recursive $\Lambda$-skeleton with $N$ cells,
$d_0=\operatorname{diam}A_0$, and let $B_0=\bigsqcup_{k=1}^MB_k$ be a
fixed finite union of boxes with side lengths $b^{(k)}_1,\dots,b^{(k)}_d$.
Then for all $c>0$ and all $\UAeps\in(0,1/2)$, with $p=1/\UALt$ and
$\UARt=1+\log_{2,+}(cd_0p)$,
\[
\Lambda_\UAeps(c)\;\le\;C(A_0,B_0)
\sum_{k=0}^{d-1}c^{\,d-1-k}\,\UALt^{\,1+k}\,\UARt^{\,1+k},
\]
with
$C(A_0,B_0)=e^{1/2}\,(3C)^{\,d}\,(1+\Lambda)^{d-1}\,2dN\,
\max(1,d_0)^{d-1}\binom{d-1}{\lfloor(d-1)/2\rfloor}
\sum_{k}\prod_{i=1}^d\bigl(1+b^{(k)}_i\bigr)$, $C$ the constant of
Theorem~\ref{u1:thm:face}.
(The constant is a function of the \emph{chosen} skeleton's data
$(N,\Lambda)$ and of $d_0$; different skeletons of the same $A_0$ may give
different values.)

More precisely, with
\[
K=e^{1/2}200^d(1+\Lambda)^{d-1}2dN
\sum_{j=1}^M\prod_{i=1}^d(1+b_i^{(j)}),
\]
one has $\Lambda_\UAeps(c)\le K\UALt\UARt(cd_0+\UALt)^{d-1}$.
\end{theorem}

\begin{proof}
Fix the chosen recursive skeleton. Its scaled cells are disjoint up to
null sets, have the same slope bound, and have all coordinate extents at
most $cd_0$. Apply plunge reduction, frequency centering, and finite
Schatten subadditivity over the cells. For each cell the face assignment
partitions its complement into at most $2d$ output pieces. The original
output $A^c$ is contained in that complement up to a null set, which does
not change the projections
(Lemma~\ref{u1:lem:skeleton-representative}), so intersecting and then
enlarging each piece is legitimate. Every resulting operator satisfies
Theorem~\ref{u1:thm:face} with $L_i,\delta\le cd_0$.
With
\[
 K=e^{1/2}200^d(1+\Lambda)^{d-1}2dN
             \sum_{j=1}^M\prod_{i=1}^d(1+b_i^{(j)}),
\]
the stronger face estimate gives the unexpanded bound
\begin{equation}\label{u1:eq:tower-strong-unexpanded}
 \Lambda_\UAeps(c)\le K\UALt\UARt(cd_0+\UALt)^{d-1}.
\end{equation}
In particular, expanding the product exactly,
\[
 \Lambda_\UAeps(c)\le K\sum_{k=0}^{d-1}
 \binom{d-1}{k}d_0^{d-1-k}c^{d-1-k}\UALt^{1+k}\UARt.
\]
Now $d_0^{d-1-k}\le\max(1,d_0)^{d-1}$,
$\binom{d-1}{k}\le\binom{d-1}{\lfloor(d-1)/2\rfloor}$, and
$\UARt\le\UARt^{1+k}$. These inequalities prove the stated tower with
$200^d$ in place of the larger factor $(3C)^d$, and hence with its stated
constant for $C=200$. No factor depending on dimension, $p$, or the scale
is suppressed. If $A_0$ is null, the operator is zero and the assertion
is immediate; otherwise the diameter is positive.
\end{proof}

\begin{corollary}[Single second logarithm]\label{u1:cor:kdl}
Under Theorem~\ref{u1:thm:main}, the range $\UALt\le cd_0$ implies
\[
\Lambda_\UAeps(c)\le K(2d_0)^{d-1}c^{d-1}\UALt\UARt
\le C'(A_0,B_0)c^{d-1}L(1+\ln_+(cd_0/L)).
\]
\end{corollary}
\begin{proof}
In \eqref{u1:eq:tower-strong-unexpanded}, use $cd_0+\UALt\le2cd_0$.
Also $\UALt\le2L$ and
$\UARt\le1+\log_{2,+}(cd_0/L)\le(1/\ln2)(1+\ln_+(cd_0/L))$.
Thus $C'=2K(2d_0)^{d-1}/\ln2$ is sufficient.
\end{proof}

Figure~\ref{fig:box-spectral-scaling} shows computed plunge counts for a
pair of squares. Panel (b) divides them by a simpler expression than the
right-hand side of \eqref{u1:eq:tower-strong-unexpanded}: it uses
$\tau=L/\ln2$ in
place of $D$, omits $K$, and uses $c$ in place of $cd_0+D$ and also in
place of $cd_0$ inside the positive-part logarithm. The plotted ratio
therefore illustrates the numerical counts, not our explicit constant.
\begin{manuscriptfigure}
\includegraphics[width=\textwidth]{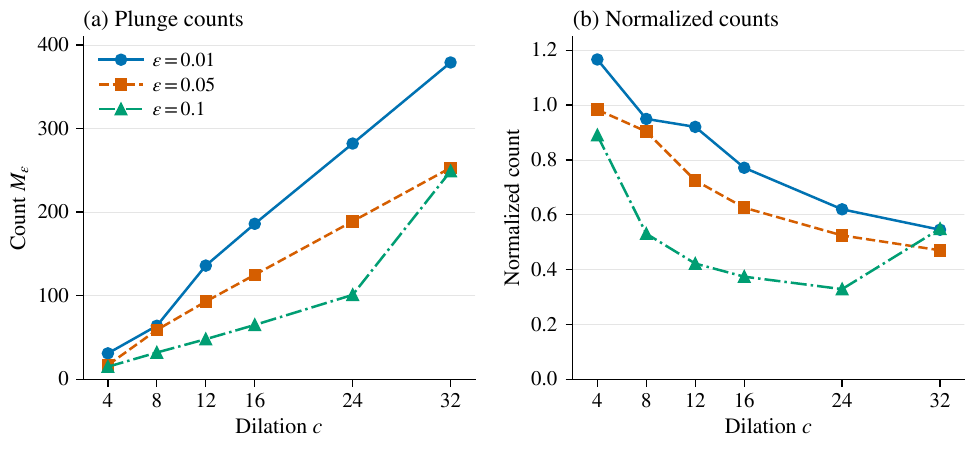}
\caption{Numerical plunge counts for \(A=B=(-1/2,1/2)^2\).
The angular-frequency convention of \eqref{eq:fourier-comparison}
uses \(2\pi B=(-\pi,\pi)^2\), giving the same \(S_{cA,B}\);
the displayed \(M_\varepsilon\) denotes \(\Lambda_\varepsilon\).
Panel (a) uses products of one-dimensional Nystr\"om eigenvalues.
The counts are identical at orders 64, 96 and 128.
Integer threshold counts need not vary smoothly with \(c\);
lines only join the six sampled dilations.
Panel (b) divides by \(c\tau(1+\log_{2,+}(c/\tau))\), where
\(\tau=L/\ln2\) and
\(D=(\ln2)\tau+\ln(1/(1-\varepsilon))\).
Theorem~\ref{u1:thm:main} instead uses the explicit factor
\(KD\widetilde R(cd_0+D)\), with \(d_0=\sqrt2\) and
\(\widetilde R=1+\log_{2,+}(cd_0/D)\).
All samples satisfy \(D\le cd_0\), the range of
Corollary~\ref{u1:cor:kdl}. The ratios only illustrate the computed
counts; we do not use them to fit the constant in the theorem or to claim
asymptotic sharpness.}
\label{fig:box-spectral-scaling}
\end{manuscriptfigure}

\section{Stability under spatial approximation}
\label{u1:sec:t1}

The estimates of Sections~\ref{u1:sec:prelim} and~\ref{sec:boxes}
apply to spatial sets that carry a recursive skeleton. This section
compares the counts of two spatial sets at a fixed frequency set. The
comparison uses only measure, not boundary regularity, and shifts the
spectral threshold.

Throughout this section $B$ is an arbitrary fixed measurable set of finite
measure (not necessarily a box), and $E,E'\subset\UAR^d$ are measurable of finite
measure. Set $W_E:=Q_BP_E$. Since $Q_B$ is an orthogonal projection,
$W_E^{*}W_E=P_EQ_BP_E=S_E$, so
\begin{equation}\label{u1:t1:eq:sv}
\lambda_n(S_E)=s_n(W_E)^2,\qquad
\UALam(E,B)=\#\{n:\sqrt\UAeps<s_n(W_E)<\sqrt{1-\UAeps}\}.
\end{equation}
The plunge count is thus a singular-value count of $W_E$, and $W_E$
depends linearly on the indicator function of $E$, which simplifies the perturbation estimate.

\subsection{The Hilbert--Schmidt identity}
\begin{lemma}[HS identity]\label{u1:t1:lem:hs}
$\UAnorm{Q_B(P_E-P_{E'})}_{\UAHS}^2=\UAabs{E\triangle E'}\,\UAabs{B}$.
\end{lemma}
\begin{proof}
$Q_B(P_E-P_{E'})$ has kernel $g(x-y)m(y)$ with $g=\UAF^{-1}\UAind_B$ and
$m=\UAind_E-\UAind_{E'}$. By Plancherel $\UAnorm g_{L^2}^2=\UAabs B$, so
$\UAnorm{Q_B(P_E-P_{E'})}_{\UAHS}^2=\iint\UAabs{g(x-y)}^2\UAabs{m(y)}^2\,dx\,dy
=\UAabs B\!\int\UAabs{m}^2=\UAabs B\,\UAabs{E\triangle E'}$,
since $\UAabs m=1$ exactly on $E\triangle E'$.
\end{proof}

\subsection{The perturbation lemma}
\begin{theorem}[Perturbation lemma; two-sided]\label{u1:t1:thm:pert}
Put $\Delta:=\UAabs{E\triangle E'}\,\UAabs B$.  For every $0<\eta<\UAeps$,
\[
 \UALam(E,B)\le\Lambda_{\UAeps-\eta}(E',B)+\frac{\Delta}{\eta}.
\]
For every $\eta>0$ with $\UAeps+\eta<\tfrac12$,
\[
 \Lambda_{\UAeps+\eta}(E',B)-\frac{\Delta}{\eta}\le\UALam(E,B).
\]
Thus both inequalities hold simultaneously when
$0<\eta<\min\{\UAeps,\tfrac12-\UAeps\}$.
\end{theorem}
\begin{proof}
Set $T_E=Q_BP_EQ_B=W_EW_E^*$.  Its nonzero eigenvalues, with
multiplicity, are those of $S_E=W_E^*W_E$.  If
$D_+=E\setminus E'$ and $D_-=E'\setminus E$, then
\[
 T_E-T_{E'}=Q_BP_{D_+}Q_B-Q_BP_{D_-}Q_B.
\]
The two terms on the right are positive trace class and, by
Lemma~\ref{u1:t1:lem:hs} applied with the other set empty,
\[
 \operatorname{Tr}(Q_BP_DQ_B)=\UAnorm{P_DQ_B}_{\UAHS}^2=\UAabs D\,\UAabs B.
\]
Consequently $\UAnorm{T_E-T_{E'}}_1\le\Delta$. By the same identity $T_E$ and
$T_{E'}$ are themselves positive trace-class operators, with traces
$\UAabs E\UAabs B$ and $\UAabs{E'}\UAabs B$, so their eigenvalues may be enumerated in
nonincreasing order.  If $(\lambda_n)$ and
$(\lambda_n')$ are the eigenvalues of $T_E$ and $T_{E'}$ in nonincreasing
order, we can prove the required trace-norm eigenvalue comparison as follows. Write $R=T_E-T_{E'}=R_+-R_-$ for its positive and negative spectral
parts, and put $C=T_E+R_-=T_{E'}+R_+$. This positive trace-class operator
dominates both operators. The min--max principle gives
$\lambda_n(C)\ge\max(\lambda_n,\lambda'_n)$, with zeros appended when
necessary. Thus
\[
\sum_n|\lambda_n-\lambda'_n|
\le\sum_n(2\lambda_n(C)-\lambda_n-\lambda'_n)
=2\UATr C-\UATr T_E-\UATr T_{E'}=\UATr|R|.
\]
Together with the preceding bound this proves
\[
 \sum_n\UAabs{\lambda_n-\lambda_n'}\le\UAnorm{T_E-T_{E'}}_1\le\Delta.
\]
At most $\Delta/\eta$ indices therefore satisfy
$\UAabs{\lambda_n-\lambda_n'}\ge\eta$.  Every remaining index counted by
$\UALam(E,B)$ is counted by $\Lambda_{\UAeps-\eta}(E',B)$, proving the upper
comparison.  Likewise every remaining index counted by
$\Lambda_{\UAeps+\eta}(E',B)$ is counted by $\UALam(E,B)$, proving the lower
comparison.
\end{proof}

The difference $Q_B(P_E-P_{E'})$ is Hilbert--Schmidt, but the positive
operators $Q_BP_EQ_B$ and $Q_BP_{E'}Q_B$ differ by a trace-class
operator. It is the trace-class bound that gives the linear correction
$\Delta/\eta$, at the price of a shifted spectral threshold. No
regularity of the boundary is needed. We do not claim an optimal
stability exponent. Appendix~\ref{app:method-tests} works out the
sufficient bound that results from one particular spatial approximation
scheme.

The interval example in Figure~\ref{fig:spatial-stability-mechanism} illustrates the shifted thresholds while keeping the frequency set fixed.
\begin{manuscriptfigure}
\centering
\includegraphics[width=\textwidth]{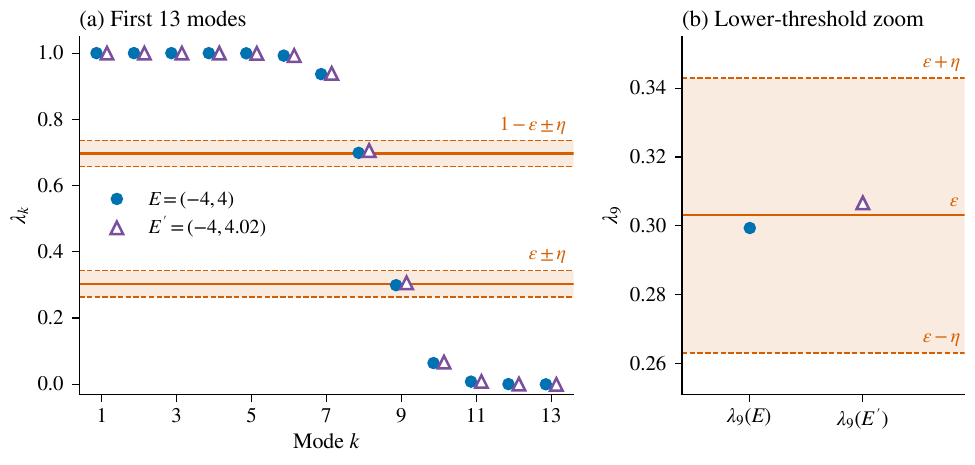}
\caption{The shifted-threshold mechanism of Theorem~\ref{u1:t1:thm:pert}
at fixed frequency set $B=(-1/2,1/2)$, for $E=(-4,4)$ and
$E'=(-4,4.02)$, so $\Delta=|E\triangle E'|\,|B|=0.02$.  Spectra are
floating-point Nystr\"om approximations (Gauss--Legendre, kernel
$\sin(\pi(x-y))/(\pi(x-y))$, orders $128,192,256$, agreeing to $10^{-9}$ on
the first $13$ modes); no rigorous eigenvalue error bounds are given.
The threshold $\varepsilon\approx0.303033$ is chosen from the data as the
midpoint of the two ninth eigenvalues; $\eta=0.04<\min\{\varepsilon,
\frac12-\varepsilon\}$, $\Delta/\eta=0.5$.  (a)~First $13$ modes with the
bands $\varepsilon\pm\eta$ and $1-\varepsilon\pm\eta$.  (b)~Zoom at the
lower threshold; the upper edge $1-\varepsilon$ moves to
$1-\varepsilon\mp\eta$ at the same time.  Here $\lambda_8(E)\approx0.69884$ and $\lambda_8(E')\approx0.70597$
both exceed $1-\varepsilon\approx0.69697$, the first by only $0.00187$.
Thus neither eighth mode is counted at threshold $\varepsilon$.
With $B$ suppressed in the notation, strict counts
$\varepsilon<\lambda<1-\varepsilon$: $\Lambda_\varepsilon(E)=0$,
$\Lambda_\varepsilon(E')=1$, $\Lambda_{\varepsilon+\eta}(E')=0$,
$\Lambda_{\varepsilon-\eta}(E')=2$, hence $-0.5\le0\le2.5$.  Both spectral boundaries shift together, as required by the theorem.}
\label{fig:spatial-stability-mechanism}
\end{manuscriptfigure}

For comparison, \cite[Theorem 1.2]{AHIM} allows simultaneous bounded
perturbations of the spatial and frequency sets in $d\ge2$, estimates the
off-diagonal Schatten mass through grid covering numbers, and gives a
count at the same spectral threshold. That conclusion is different from
the one above, which has a measure correction and a shifted threshold.

\section{Concluding discussion}\label{sec:discussion}
For admissible spatial sets and box frequency sets, the rate
$c^{d-1}D(1+\ln_+(cd_0/D))$ in the range $c\ge2$, $D\le cd_0$ was already
known \cite{KDL,AHIM}. The coordinate approach adds a constant that can be
written down from a chosen decomposition of the spatial set. In a fixed
dimension, the slope $\Lambda$, the number of cells $N$ and the sides of
the boxes determine the factor $K$ in Theorem~\ref{u1:thm:main}; the
diameter enters through $\widetilde R$ and $(cd_0+D)^{d-1}$. In the form
\eqref{u1:eq:tower-strong-unexpanded} the estimate holds for every $c>0$
and $0<\varepsilon<1/2$. The slope $d-1$ is optimal for the simplex and
the ball, and our constructions attain it.

The geometric constructions leave several questions open. For the ball,
$2^{d-1}d!$ is the number of cells in one construction, and we do not
know the minimal number of cells of slope $d-1$. For axis-aligned
ellipsoids the constructed slope $\max_e a_e\sum_{i\ne e}a_i^{-1}$ is an
upper bound for $\Lambda(E)$. It is optimal when all semi-axes agree; for
unequal semi-axes we make no claim of sharpness. The construction for polytopes gives a finite
constant that depends on a choice of coordinate flags and is not uniform
over shapes. The statement for definable sets rests on Paw\l ucki's
theorem and gives neither sharp constants nor quantitative counts. For
$C^1$ convex bodies in $\mathbb R^3$ our construction works for every
slope greater than $2$. The ball attains the slope $2$, and it remains
open whether every such body does.
Beyond the planar and $C^1$ three-dimensional classes, does every bounded
convex body have a finite recursive skeleton? Is the slope $d-1$ always
available for convex polytopes or convex bodies? How many cells and
interfaces are needed at a prescribed slope? These questions are stated
in Open questions~\ref{u1:gap:genconv}. The example there, which is not
convex, shows that for general sets a bound on the slope alone does not
bound the number of cells in terms of the dimension.

On the analytic side, the single-logarithm form in
Corollary~\ref{u1:cor:kdl} uses $D\le cd_0$, and the estimate for rough
sets in Theorem~\ref{u1:t2:thm:main} is stated for $c\ge2$ in the same
range; we do not claim a sharp bound in the deep tail. The constant
$200^d$ is explicit but not optimized. The stability estimate of
Theorem~\ref{u1:t1:thm:pert} holds for a fixed frequency set, with a
shifted threshold and the correction $|E\triangle E'|\,|B|/\eta$, and we
do not claim an optimal stability exponent. The envelope in
Proposition~\ref{u1:t1:prop:obstr} describes only what the stated
single-resolution estimates give. It does not rule out other
approximation schemes or the multiscale Whitney argument.

\appendix
\section{Rough spatial sets: the single-logarithm upper bound}\label{u1:sec:t2}

For spectral counts in this appendix set $p=1/D$ and
$D=\widetilde L$; the local lemmas state their own independent
exponent ranges.

\subsection{Relation to the KDL argument}
For a bounded spatial set of finite upper Minkowski boundary content and a
fixed finite union of parallelepipeds with disjoint interiors, both of positive
measure, Kulikov and Dam Larsen \cite[Theorem~1.3]{KDL} prove the upper bound
$C c^{d-1}L\log(\alpha c/L)$ for $c\ge2$ and $\alpha^{-c}<\varepsilon<1/2$, where
$\alpha\ge4$ depends on the sets. The proof below
uses the same Whitney geometry with the one-dimensional gap and mass
estimates of Section~\ref{u1:sec:prelim}, for finite unions of
axis-parallel boxes, and so recovers their upper rate for this class in
the range of Theorem~\ref{u1:t2:thm:main}.

\subsection{Whitney geometry and finite-scale boundary counts}
For a bounded admissible $A_0$ put $U=\operatorname{int}A_0$. Finite upper
Minkowski content implies $|\partial A_0|=0$; moreover
$A_0\triangle U\subset\partial A_0$ and $\partial U\subset\partial A_0$. Hence
$P_{cA_0}=P_{cU}$, and we apply Whitney geometry to the bounded open
representative $U$.

\begin{lemma}[Whitney cubes with separation]\label{u1:t2:lem:whit}
Every bounded open set $U$ has a countable family of dyadic cubes with
pairwise disjoint interiors, covering $U$ up to a null set, such that
\[
2\UAdiam Q_0\le\UAdist(Q_0,U^c)\le6\UAdiam Q_0.
\]
The concentric double of every cube lies in $U$. For cubes of side
$2^{-l}$ write $U_l$ for the corresponding family.
\end{lemma}
\begin{proof}
Take the maximal dyadic cubes satisfying $\UAdist(Q_0,U^c)\ge2\UAdiam Q_0$.
Every point of $U$ off the dyadic grid hyperplanes lies in arbitrarily
small eligible cubes, and boundedness ensures a maximal ancestor. Dyadic
nesting gives disjoint interiors. If $\widehat Q_0$ is the parent of a
maximal cube, then $\UAdist(\widehat Q_0,U^c)<2\UAdiam\widehat Q_0
=4\UAdiam Q_0$. Hence
$\UAdist(Q_0,U^c)\le\UAdist(\widehat Q_0,U^c)+\UAdiam\widehat Q_0
<6\UAdiam Q_0$. Points of the concentric double are within
$\UAdiam Q_0/2$ of $Q_0$, proving its containment.
\end{proof}

\begin{lemma}[Finite-scale boundary counts]\label{u1:t2:lem:count}
Suppose $U$ is bounded and open and $\UAMink^*(\partial U)<\infty$.
For each fixed $R_0>0$ there is a finite $C_M=C_M(U,R_0)$ such that
\[
\#U_l\le C_M2^{(d-1)l}
\]
for every $l$, and the collar $\{\UAdist(\cdot,\partial U)<r\}$ is covered
by at most $C_Mr^{-(d-1)}$ axis-parallel cubes of side $r$, for all
$0<r\le R_0$.
\end{lemma}
\begin{proof}
If $U=\varnothing$, both counts are zero. Otherwise, for every finite $R>0$, the quantity
\[
M_U(R):=\sup_{0<t\le R}\frac{|\{\UAdist(\cdot,\partial U)<t\}|}{2t}
\]
is finite: the limsup controls small $t$, and boundedness controls the
remaining compact interval of scales. A Whitney cube of side $s$ lies in
the collar of width $7\sqrt d\,s$. Their disjoint volumes give
$\#U_l\le14\sqrt d\,M_U(7\sqrt d\,\UAdiam U)s^{-(d-1)}$.
For the collar cover use a grid of side $r$ and retain its cubes meeting
the collar. Their union lies in the collar of width $(1+\sqrt d)r$;
hence their number is at most
$2(1+\sqrt d)M_U((1+\sqrt d)R_0)r^{-(d-1)}$.
Take $C_M$ to be the larger of the two constants. Boundary grid faces
are included in the covering cubes and do not affect their volumes.
\end{proof}

Figure~\ref{fig:boundary-tubes} shows the tube normalization on two
convex examples.
\begin{manuscriptfigure}
\includegraphics[width=\textwidth]{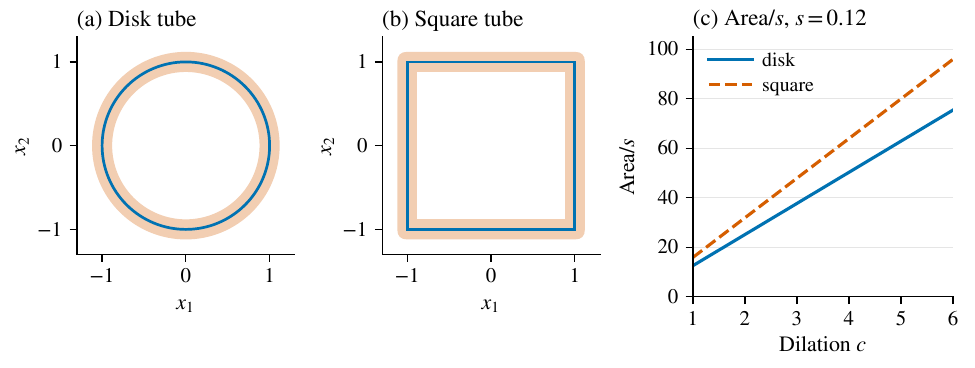}
\caption{Two elementary Euclidean boundary tubes.
Let \(E\) be the unit disk or the square \((-1,1)^2\), with
perimeters \(2\pi\) and \(8\), respectively.
Write \((\partial(cE))_s=\{x:\operatorname{dist}_2(x,\partial(cE))<s\}\);
\(s\) is the tube half-width, corresponding to \(t\) in our
Minkowski-content definition.
The exact areas are \(4\pi cs\) and \(16cs+(\pi-4)s^2\) for \(0<s<c\).
Panel (c) fixes \(s=0.12\) and \(1\le c\le6\), plotting area divided
by \(s\); the square curve is affine in \(c\).
In the definition of content, and in \(M_U(R)\) in the proof of
Lemma~\ref{u1:t2:lem:count}, we divide by \(2s\).
With this normalization the disk value equals its limiting content
\(2\pi c\), while the square value differs from \(8c\) by
\((4-\pi)s/2\). These convex examples only clarify the normalization;
they do not show how control at intermediate scales can fail for general
admissible sets.}
\label{fig:boundary-tubes}
\end{manuscriptfigure}

These are the Whitney and collar counts used in \cite[Section~4]{KDL}.
They depend on the range of scales, and this is essential. For $d\ge2$,
asymptotic Minkowski content alone gives no uniform bound, at
intermediate scales $r$, for the number of covering cubes of side $r$
relative to $r^{-(d-1)}$. For example, $n^d$ holes of radius $n^{-3}$ on a
regular grid in a fixed cube have bounded total boundary content, but at
scales comparable to $n^{-1}$ their boundaries need of order $n^d$ cubes.
The theorem below therefore uses $C_M(U,7\sqrt d\,d_0)$, not merely the
asymptotic content.

\subsection{A physical-scale cube estimate}
In the next lemma $0<p\le1$, and $Q_m$ denotes the one-dimensional band
projection with frequency interval $(-b_m/2,b_m/2)$, acting in the
coordinate $x_m$.
\begin{lemma}[Separated cube bound]\label{u1:t2:lem:cube}
Let $Q=cQ_0$ for a Whitney cube $Q_0$, let $\widetilde Q$ be its concentric
double, and let $s$ be its side. For a centered frequency box of sides $b_m$,
\[
\|P_{\widetilde Q^c}Q_{B^\circ}P_Q\|_p^p
\le10D\sum_{k=1}^d\prod_{m\ne k}N_{p/2}(s,b_m),\qquad D=1/p.
\]
In particular, if $s\ge D$ and $\bar b=\max_m b_m$, this is at most
$10dD\,s^{d-1}(\pi e\bar b+7)^{d-1}$.
\end{lemma}
\begin{proof}
Write $Q=\prod_m I_m$ and $\widetilde Q=\prod_m\widetilde I_m$.
Partition the output by the first coordinate outside $\widetilde I_m$.
The resulting $d$ tensor terms have the separating factor
$P_{\widetilde I_k^c}Q_kP_{I_k}$; its gap is $s/2$, so
Lemma~\ref{u1:d2:lem:gap} bounds its mass by $10/p$. The preceding tensor factors are
$P_{\widetilde I_m}Q_mP_{I_m}$ and the subsequent factors are $Q_mP_{I_m}$;
each has mass at most $N_{p/2}(s,b_m)$. Subadditivity and tensor
multiplicativity prove the first assertion. The boundary-layer estimate
$N_{p/2}(s,b)\le\pi ebs+1+6D\le(\pi eb+7)s$ for $s\ge D\ge1$
gives the second.
\end{proof}

\subsection{The rough/box estimate}
\begin{theorem}[Rough spatial sets against box frequencies]
\label{u1:t2:thm:main}
Let $A_0$ be bounded and admissible, $d_0=\UAdiam A_0$, and let
$B_0=\bigsqcup_{n=1}^{M_0}B_n$ be a finite union of axis-parallel boxes.
For $c\ge2$, $0<\UAeps<1/2$, and $D=\UALt\le cd_0$,
\[
\Lambda_\UAeps(cA_0,B_0)\le C(A_0,d,B_0)c^{d-1}\UALt\UARt,
\qquad \UARt=1+\UAlogp(cd_0/\UALt).
\]
Put $U=\operatorname{int}A_0$, $\kappa_d=7\sqrt d$, and
$\bar b_n=\max_m b_m^{(n)}$. One admissible constant is
\[
\begin{split}
C(A_0,d,B_0)=e^{1/2}C_M(U,\kappa_dd_0)\sum_{n=1}^{M_0}
\bigl[&10d(\pi e\bar b_n+7)^{d-1}\\
&+(\pi e\kappa_d\bar b_n+7)^d\bigr].
\end{split}
\]
It is independent of $\UAeps$ in this range. Zero-measure components can be
discarded; if $A_0$ or $B_0$ is null the count is zero.
\end{theorem}
\begin{proof}
Finite boundary content makes $A_0\triangle U$ null. Work with $A=cU$,
center each frequency component by modulation, and use plunge reduction.
Split its Whitney cubes at physical side $s=D$.
For $s\ge D$, their number at a given side is at most
$C_M(c/s)^{d-1}$. Because $\widetilde Q\subset A$, the output $A^c$
is contained in $\widetilde Q^c$, so Lemma~\ref{u1:t2:lem:cube} gives
$10dC_Mc^{d-1}D(\pi e\bar b+7)^{d-1}$ per scale. There are at most
$1+\log_2(cd_0/D)=\UARt$ scales; the assertion also holds when there
are no cubes of side at least $D$.

The union $C_<$ of the smaller cubes lies, in reference coordinates,
in the collar of width $r=\kappa_dD/c\le\kappa_dd_0$.
Lemma~\ref{u1:t2:lem:count} covers it by at most
$C_Mr^{-(d-1)}\le C_M(c/D)^{d-1}$ cubes, each of physical side
$\kappa_dD$. Disjointize their intersections with $C_<$ to obtain
measurable input pieces $E_j$. Dropping the output projection and enlarging
each input to its covering cube gives
\[
\|Q_{B^\circ}P_{E_j}\|_p^p
\le\prod_m(\pi e b_m\kappa_dD+1+6D)
\le D^d(\pi e\kappa_d\bar b+7)^d.
\]
The collar budget is consequently
$C_Mc^{d-1}D(\pi e\kappa_d\bar b+7)^d$.
The finite collar sum and the finitely many retained Whitney scales give
a finite $S_p$ sum; their input partition reconstructs the original
operator. Add both bounds, use $\UARt\ge1$, sum over the frequency boxes,
and multiply by $e^{1/2}$.
\end{proof}

The collar contributes separately to the constant, even when
$\UARt=1$. The result recovers the single second logarithm of
\cite[Theorem~1.3]{KDL} when the boxes are axis-parallel. Passing
to $L(1+\ln_+(cd_0/L))$ changes the constant by at most a
universal factor.

\section{Method-specific approximation limits}\label{app:method-tests}\label{sec:method-limits}
The result in this appendix concerns one approximation procedure and
applies only under the stated hypotheses. It does not rule out other
decompositions, or arguments that use cancellation.

\subsection{The single-resolution comparison envelope}
\label{u1:t1:sec:obstr}
The perturbation lemma suggests approximating an admissible set by a skeleton
set at one geometric scale.  We compute the upper envelope that results
from standard estimates for the collar, the number of cells and the
perturbation.

Fix $d\ge2$, $0<\UAeps<\tfrac12$, and $0<\eta<\UAeps$.  Let $A_0$ be admissible
with $M=\UAMink^*(\partial A_0)>0$, let $B_0$ be a box union with
$\beta=\UAabs{B_0}>0$, and put $A=cA_0$.  Suppose that for $0<h\le h_0$ a
skeleton approximant $A_h$ satisfies
\[
 \UAabs{A\triangle A_h}\le C_{\rm col}Mc^dh
\]
and, at the shifted spectral parameter,
\[
 \Lambda_{\UAeps-\eta}(A_h,B_0)
 \le \kappa M h^{-(d-1)}c^{d-1}\Phi_{\UAeps-\eta},
\]
where the constants $C_{\rm col},\kappa>0$ are independent of $h$ and, in the comparison below, of $c$ and $\UAeps$, and
$\Phi_\theta=L_\theta R_\theta$ only on a range where $R_\theta>0$ and the
approximant theorem supplies that leading-regime form.
Here $L_\theta$ and $R_\theta$ denote the spectral logarithm and the
positive logarithmic factor of that assumed leading bound at spectral
parameter $\theta$; outside this range $\Phi_\theta$ is not used.

\begin{proposition}[Single-resolution comparison envelope]
\label{u1:t1:prop:obstr}
Under the preceding hypotheses,
\[
 \UALam(A,B_0)\le
 \inf_{0<h\le h_0}\left[a_\eta h^{-(d-1)}+b_\eta h\right],
\]
where
\[
 a_\eta=\kappa M c^{d-1}\Phi_{\UAeps-\eta},
 \qquad
 b_\eta=\frac{C_{\rm col}M\beta c^d}{\eta}.
\]
The unrestricted minimizer is
\[
 h_\eta^*=\left[
 \frac{(d-1)\kappa\Phi_{\UAeps-\eta}\eta}{C_{\rm col}\beta c}
 \right]^{1/d}.
\]
If $h_\eta^*\le h_0$, then
\[
 a_\eta(h_\eta^*)^{-(d-1)}+b_\eta h_\eta^*
 =d(d-1)^{-(d-1)/d}a_\eta^{1/d}b_\eta^{(d-1)/d}.
\]
In particular, with $\eta=\UAeps/2$, $h_\eta^*\le h_0$ and
$\Phi_{\UAeps/2}\asymp\Phi_\UAeps$ in the applicable shifted range, this envelope
has scale
\[
 M\kappa^{1/d}(C_{\rm col}\beta)^{(d-1)/d}
 c^{(d^2-1)/d}\Phi_\UAeps^{1/d}\UAeps^{-(d-1)/d}
 \;=\;M\kappa^{1/d}(C_{\rm col}\beta)^{(d-1)/d}\;
 c^{d-1}\Phi_\UAeps\Bigl(\frac{c}{\UAeps\,\Phi_\UAeps}\Bigr)^{(d-1)/d}.
\]
Thus the ratio of this envelope to the target scale
$c^{d-1}\Phi_\UAeps$ contains the displayed factor, which includes a power $c^{(d-1)/d}$
of the dilation \emph{and} a power $\UAeps^{-(d-1)/d}$ of $1/\UAeps$; the latter
is exponential in $L$, not logarithmic. Thus these
estimates alone do not yield the target bound.
\end{proposition}

\begin{proof}
Theorem~\ref{u1:t1:thm:pert}, applied with $E=A$, $E'=A_h$, and margin $\eta$,
gives
\[
 \UALam(A,B_0)\le\Lambda_{\UAeps-\eta}(A_h,B_0)
 +\frac{\UAabs{A\triangle A_h}\beta}{\eta}.
\]
The two assumed estimates give the envelope.  Differentiating
$a_\eta h^{-(d-1)}+b_\eta h$ gives the stated minimizer and minimum; the last
display follows by taking $\eta=\UAeps/2$.
\end{proof}

\begin{remark}[Reading of the envelope]
Minimizing an upper envelope does not bound other single-resolution
constructions from below.  For example, if $A$ itself already
has a skeleton, one may take $A_h=A$ with zero error, a choice that the
worst-case collar term does not reflect.
Proposition~\ref{u1:t1:prop:obstr} therefore neither rules out
single-resolution approximation as such nor applies to the multiscale Whitney
argument of Section~\ref{u1:sec:t2}.
\end{remark}

\subsection*{AI declaration}
HRT Axiom and OpenAI GPT models assisted with theorem and proof
development and manuscript preparation. The author takes full
responsibility for the manuscript.

\bigskip
\noindent\begin{minipage}{\textwidth}
\small
\textsc{Harmonic Research \& Technologies, LLC, New York, USA}\\
\textit{Email address:} \href{mailto:afard@harmonicrt.com}{afard@harmonicrt.com}
\end{minipage}
\end{document}